\documentclass[12pt]{amsart}
\usepackage{amssymb}
\usepackage{amsmath, amscd}
\usepackage{amsthm}
\usepackage{ulem}
\usepackage{latexsym}
\usepackage{amsmath}
\usepackage{amsfonts}
\usepackage{amscd}

\newtheorem{theorem}{Theorem}[section]

\newtheorem{proposition}[theorem]{Proposition}
\newtheorem{lemma}[theorem]{Lemma}

\newtheorem{corollary}[theorem]{Corollary}

\newtheorem{example}[theorem]{Example}
\newtheorem{definition}[theorem]{Definition}

\def\Aut{\mathop{\rm Aut}\nolimits}
\def\End{\mathop{\rm End}\nolimits}

\def\Hom{\mathop{\rm Hom}\nolimits}

\def\Z{{\mathbb Z}}
\def\Q{{\mathbb Q}}

\def\bar{\overline }

\def\a{\alpha}
\def\b{\beta}
\def\g{\gamma}

\def\n{\nu}

\def\f{\phi}

\def\l{\lambda}

\def\d{\delta}

\def\n+1d{{}^{ n+1 \downarrow }\l}

\def\to{\rightarrow}

\newcommand{\fic}{fully invariant (characteristic)}
\newcommand{\qc}{\mathbb{Z}(p^\infty)}

\long\def\alert#1{\smallskip\line{\hskip\parindent\vrule%
\vbox{\advance\hsize-2\parindent\hrule\smallskip\parindent.4\parindent%
	\narrower\noindent#1\smallskip\hrule}\vrule\hfill}\smallskip}

\date\today

\begin{document}

\author[P. Danchev]{Peter Danchev}
\address{Institute of Mathematics and Informatics, Bulgarian Academy of
Sciences, 1113 Sofia, Bulgaria}
\email{danchev@math.bas.bg; pvdanchev@yahoo.com}
\author[B. Goldsmith]{Brendan Goldsmith}
\address{Technological University, Dublin, Dublin 7, Ireland}
\email{brendan.goldsmith@TUDublin.ie; brendangoldsmith49@gmail.com}
\author[F. Karimi]{Fatemeh Karimi}
\address{Department of Mathematics, Payame Noor University, Tehran, Iran}
\email{fatemehkarimi@pnu.ac.ir; fatemehkarimi63@yahoo.com}

\date\today

\vskip1.0pc

\title[A Simple Introduction to Inertia]{A Gentle Introduction to Inertia \\ via Abelian Groups}

\maketitle

\begin{abstract} Our objective is to present an easy introduction to the  notion of inertia in algebra by using  Abelian group theory. In fact, the principal goal of this expository article is to acquaint the reader, not directly involved in the subject, with some of the fundamental methods used and to give accessible accounts of some important results. We use the well-known concepts of fully invariant and characteristic subgroups as an easy introduction to the deeper concepts.
\end{abstract}

\section{Introduction and Motivation}\label{intro}

The purpose of this work is to present a straightforward, and hence the word \lq gentle\rq, introduction to the various notions of inertia in algebra. We emphasize that it is neither a standard research-type paper not a comprehensive survey of the notions, rather it is an expository paper aimed at non-specialists.

The idea of inertia, or an inert subgroup of a group, seems to have originated from the group theorist Otto Kegel and focused on a natural extension of the notion of a normal subgroup by saying that a subgroup $H$ of a (not necessarily Abelian) group $G$ is {\it inert} if the index $\mid H : g^{-1}Hg \cap H \mid$ is finite for all elements $g \in G$; the conjugations $g^{-1}Hg$ can, of course, be interpreted as actions of inner automorphisms. Since the initial approach a number of other areas has been influenced by the fundamental concepts of inertia; most recently, work on algebraic and intrinsic entropy has focused attention on inertia. A comprehensive survey of these developments may be found in \cite{DDR} and the many references in its bibliography.

By restricting attention to additively written Abelian groups, it is possible to present the various notions of inertia in a more approachable algebraic fashion. Of particular importance is the simplification arising from the fact that the key notion of a subgroup $H$ being of finite index in the group $G$, translates into the algebraic notion of the factor group $G/H$ being a finite Abelian group. So, hereafter, we shall consider additively written Abelian groups and the word group shall indicate such an Abelian group; there will, of course, be occasions when we wish to refer to the associated automorphism group of our Abelian group and this will be a multiplicatively written group that is not, in general, Abelian. This distinction will always be clear from the context.

The reader should be familiar with some of the basic ideas of Abelian Group Theory. For example, Kaplansky's famous monograph \cite{Kap} gives a \lq gentle\rq \ introduction in chapters I - X. A more comprehensive account may be found in the first volume of Fuchs's Infinite Abelian Groups \cite{F1} and, indeed, the later single volume Abelian Groups \cite{F} gives a very comprehensive account of the current state of the subject. Some knowledge of torsion-free groups is also useful; in particular, familiarity with the so-called rational groups (subgroups of the additively written group $\Q$ of rational integers) is assumed.

The most basic notions of inertia are entirely centered on the following concepts:

\medskip

$\bullet$ A subgroup $H$ of the group $G$ is said to be {\it fully inert in $G$} if the quotient $(H + \phi(H))/H$ is finite for every endomorphism $\phi$ of $G$;

\medskip

$\bullet$ A subgroup $H$ of the group $G$ is said to be {\it characteristically  inert in $G$} if the quotient $(H + \alpha(H))/H$ is finite for every automorphism $\alpha$ of $G$.

\medskip

It is clear that fully invariant and characteristic subgroups satisfy the respective notions above, and, in fact, such subgroups will be a recurring theme in our presentation.

\medskip

Our terminology and notation are mainly in agreement with those from \cite{F1, F} and \cite{Kap}. For instance, $\Z$ denotes the {\it infinite cyclic} group, $\Z(p^n)$ denotes the {\it finite cyclic} group of prime order $p^n$,  $\Z(p^{\infty})$ denotes the {\it Pr\"ufer quasi-cyclic} $p$-group and $G[p^n] := \{g\in G ~|~ p^ng=0\}$ is the $p^n$-{\it socle} of $G$. The endomorphism ring and automorphism group of a group $G$ are denoted by $\End(G)$ and $\Aut(G)$, respectively.

\medskip

The paper is presented in seven sections. In fact, after this Introduction, we begin in Section \ref{fic} with a review of the core concepts of fully invariant and characteristic subgroups, finishing the work in a subsection with an investigation of a simple concept of minimal pure invariance which will provide some motivation for later material. We follow this with the short Section 3 in which we are introducing commensurable subgroups, a notion which plays a key role in many discussions of inertia.

In Section \ref{IS}, we look in more detail at the notions of fully inert and characteristically inert subgroups defined above, indicating in particular, the role played by the prime $2$ when discussing these concepts in the context of direct sums. We also include a subsection focussing on rational groups.

In Section \ref{minfcert}, we introduce the important notions of minimal full and minimal characteristic inertia, where a group $G$ is said to have minimal full (resp., characteristic) inertia if every fully inert (resp., characteristically inert) subgroup of $G$ is commensurable with a fully invariant (resp., characteristic) subgroup of $G$. In this section, we also present a more in-depth view of minimal inertia culminating in a direct and easily understood proof of the known results that the classes of free groups and of direct sums of cyclic $p$-groups both have minimal full inertia.

In the penultimate Section \ref{unicon}, we return again to fully invariant and characteristic subgroups but this time we impose a uniform condition on them, which allows us to give a complete characterization of such groups. Guided by this, we consider the analogous situation for uniformly fully inert and characteristically inert subgroups finishing with a proof that such a uniformly fully inert subgroup of any Abelian group $G$ is commensurable with a fully invariant subgroup of $G$.

The paper finishes in Section \ref{conc} with some concluding remarks on further notions of inertia and references to where they may be found in the existing literature.

\section{Fully Invariant and Characteristic Subgroups}\label{fic}

As the title of this section suggests, our interest here encompasses two dynamic areas of an investigation, that are, fully invariant and characteristic subgroups.

\medskip

As a point of departure, let us recall some relevant information. We begin here by summarizing our current state of knowledge with respect to these two concepts. In fact, the notions of fully invariant and characteristic substructures are of importance in many areas of algebra. In these notes, we will concentrate on Abelian groups.

\begin{definition} A subgroup $H$ of a group $G$ is said to be {\it fully invariant} in $G$ if $\f(H) \leq H$ for all endomorphisms $\f$ of $G$; it is said to be {\it characteristic} in $G$ if $\theta(H) = H$ for all automorphisms $\theta$ of $G$.
\end{definition}

It is usual to give the definition of a characteristic subgroup in terms of equality thus: $H$ is said to be characteristic in $G$ if $\theta(H) = H$ for all automorphisms $\theta$ of $G$. In fact, it is true and easy to show  that $H$ is characteristic in $G$ if, and only if, $\theta(H) \leq H$ for all automorphisms $\theta$ of $G$.

\medskip

Furthermore, for a group $G$, let $\mathcal{F}(G)$ denote the set of all fully invariant subgroups of $G$; respectively, $\mathcal{C}(G)$ will denote the set of all characteristic subgroups of $G$. Clearly, $\mathcal{F} (G) \subseteq \mathcal{C} (G)$ always holds.

In general, the inclusion is strict, even for finite groups; the standard example for finite $2$-groups is the group $G = \langle a \rangle \oplus \langle b\rangle$, where $o(a) = 2, \ o(b) = 8$. Then, the subgroup $H = \langle a + 2b, a - 2b\rangle$ is characteristic in $G$, but manifestly {\it not} fully invariant in $G$ -- see, for example, \cite{Kap} and \cite{F}.

\medskip

Nevertheless, it is well known that for Abelian groups which satisfy the technical condition of being transitive, characteristic $p$-groups are themselves fully invariant whenever $p>2$ - see, for instance, \cite[Theorem 26]{Kap}.

\medskip

The next example outlines the range of possibilities that can occur.

\begin{example}\label{elem} (i) If $G$ is cyclic of order $p^n$, then every subgroup of $G$ is \fic \ in $G$;
(ii) If $\End(G) \cong \Z$, then every subgroup of $G$ is \fic \ in $G$;

(iii) If $G = \bigoplus\limits_\l\Z(p)$, then the only \fic \ subgroups of $G$ are $\{0\}$ and $G$;

(iv) If $G = \bigoplus\limits_\l \Q$, then the only \fic \ subgroups of $G$ are $G$ are $\{0\}$ and $G$;

(v) If $G = \qc$, then the fully invariant subgroups of $G$ are precisely the $p^n$-socles $G[p^n]$ with $0 \leq n \leq \infty$, where the term $G[p^n]$ means $\{0\}$ when $n = 0$, and the term with $n = \infty$ means $G$ itself.
\end{example}		

The proof is straightforward and thus left as an exercise.

\medskip

Full invariance has properties reminiscent of purity, although we shall see shortly that for $p$-groups, the concepts are essentially mutually exclusive.

\begin{proposition}\label{transprops} Let $C \leq B$ be subgroups of the group $A$. Then:

(i) If $C$ is \fic \ in $B$ and $B$ is \fic \ in $A$, $C$ is \fic \ in $A$;

(ii) If $C$ is \fic \ in $A$ and $B/C$ is \fic \ in $A/C$, $B$ is \fic \ in $A$.
\end{proposition}

The proof is again straightforward and so its details are skipped.	

\medskip

Suppose that $G$ is a group and $H$ is an arbitrary subgroup of $G$. Let $\mathcal{F}_*(H)$ denote the set of fully
invariant subgroups of $G$ which are contained in $H$; note that this set is non-empty since $\{0\} \in
\mathcal{F}_*(H)$. Similarly, let $\mathcal{F}^*(H)$ denote the set of fully invariant subgroups of $G$ which contain $H$; this too is non-empty since $G \in \mathcal{F}^*(H)$.

Setting $H_* := \sum\limits_{K \in \mathcal{F}_*(H)}K$ and $H^* := \bigcap\limits_{M \in \mathcal{F}^*(H)}M$, then a straightforward calculation shows that both $H_*$ and $H^*$ are fully invariant subgroups of $G$ and clearly $H_*$ is the largest fully invariant subgroup of $G$ which is contained in $H$, while $H^*$ is the smallest fully invariant
subgroup of $G$ which contains $H$. The subgroup $H_*$ is usually called the {\it fully invariant core of $H$ in $G$}; $H^*$ is called the {\it fully invariant hull of $H$ in $G$}.

\medskip

{\bf Warning:} The fully invariant core of a subgroup may be just $\{0\}$ and its hull the whole group --
consider a finite rank summand of an countable rank torsion-free divisible group!

\medskip

Our next result displays a key property of full invariance which often leads to significant simplifications in arguments.

\medskip

\begin{proposition}\label{dirsum} Suppose that $A = \bigoplus\limits_{i \in I}G_i$ and that $F$ is fully invariant in $A$. Then:
\begin{enumerate}
	\item $F = \bigoplus\limits_{i \in I}(G_i \cap F)$ and if $\pi_i: A \twoheadrightarrow G_i$ denotes the canonical projection of $A$ onto $G_i$, then $\pi_i(F) = G_i \cap F$
	\item  each $G_i \cap F$ is fully invariant in $G_i$.
\end{enumerate}
\end{proposition}

\begin{proof} Let $\pi_i: A \twoheadrightarrow G_i$ denote the canonical projections onto $G_i$. It is easy to see
that $F = \bigoplus\limits_{i \in I}\pi_i(F)$ -- in fact, since $F$ is fully invariant in $A$, $\pi_i(F) \leq F$ and it follows easily that $\pi_i(F) = G_i \cap F$, establishing (i). Suppose now that $\phi_i$ is an arbitrary
endomorphism of $G_i$. Then, $\phi_i(G_i \cap F) = \f_i\pi_i(F) \leq F$ since $F$ is fully invariant in $A$ and
$\f_i\pi_i$ can be identified with an endomorphism of $A$. Since $\f_i(G_i \cap F) \leq G_i$ also, the statement
follows.
\end{proof}

{\bf Note:} It is worth noticing that Proposition \ref{dirsum} does {\bf not} hold for characteristic subgroups: to illustrate this, just consider the group $G = A \oplus B$, where $A = \langle a\rangle, B = \langle b\rangle$ and $H$ are as in the discussion preceding Example \ref{elem} above. A simple calculation then shows that $$H \cap A = \{0\}, ~ H \cap B = \{0, 4b\},$$ so that $$(H \cap A) \oplus (H \cap B) \neq H,$$ as expected.

\medskip

It is, however, possible to salvage something from Proposition \ref{dirsum} at the expense of adding an additional hypothesis.

\begin{proposition}\label{idtwoauts} Suppose $G = A \oplus B$ and $A$ has the property that the identity, $1_A$, is
the sum of two automorphisms of $A$. Then, if $C$ is a characteristic subgroup of $G$, $C = (C \cap A) \oplus (C
\cap B)$ and $C \cap A, \ C \cap B$ are characteristic in $A, \ B$ respectively. In particular, if $A = X^{(\kappa)}$ for some group $X$ and cardinal $\kappa$, the result holds.
\end{proposition}

\begin{proof} We need to show that if $x = (a, b) \in C$, then $(0,b)$ and $(a, 0)$ are both in $C$. Now the diagonal matrix $\Delta = \left(\begin{smallmatrix}
	1& 0\\0 & 2 \end{smallmatrix}\right)$ can be expressed as the sum of the diagonal matrices ${\rm diag}\{\a_1, 1\} + {\rm diag}\{\a_2, 1\}$, where $1_A = \a_1 + \a_2$. Evidently, each diagonal matrix represents an automorphism of $G$ and so $\Delta x = (a, 2b) \in C$, whence $(0,b)$ and thus $(a,0)$ are both in $C$.

Finally, the particular observation follows from the fact that if $\kappa$ is finite, then  $\End(A)$ is then a full matrix ring over the unital ring $\End(X)$ and, as is well known, diagonal matrices over unital rings are always the sum of two invertible matrices. If $\kappa$ is infinite, then $A$ can be expressed as the sum of two summands each isomorphic to $A$ itself, and so its endomorphism ring is again a full matrix ring (over $\End(A)$ itself) and the result follows as before.
\end{proof}

Despite its simplicity, Proposition \ref{idtwoauts} will be extremely helpful in our subsequent discussions.

\medskip

An obvious question to ask is what happens in the following situation: Suppose $F$ is fully invariant in $A$ and $G$ is fully invariant in $B$, when is $F\oplus G$ fully invariant in $A \oplus B$? Fortunately, this does not present a major difficulty as the next statement demonstrates.

\begin{proposition}\label{ficonds} Suppose $X = A \oplus B$ and $F$ is fully invariant in $A$, $G$ fully invariant in $B$. Then, $F \oplus G$ is fully invariant in $X$ if, and only if, $\g(G) \leq F$ and $\d(F) \leq G$ for all homomorphisms $\g:B \to A, \d:A \to B$.
\end{proposition}

\begin{proof} Every endomorphism of $X$ can be represented as a matrix of the form $\left( \begin{smallmatrix}
	\a & \g\\
	\d & \b
\end{smallmatrix} \right)$, where $\a \in \End(A), \b \in \End(B), \g \in \Hom(B, A)$ and $\d \in \Hom(A, B)$.
Applying this matrix to $F \oplus G$, one obtains the image $(\a(F) + \g(G), \d(F) + \b(G))$ which, apparently, is
contained in $F \oplus G$ if, and only if, the stated conditions on $\g, \d$ hold.
\end{proof}

A treatment of Proposition \ref{dirsum} and the argument in Proposition \ref{ficonds} lead to the following.

\begin{corollary} \label{torcomp} If $G = \bigoplus_p G_p$ is a torsion group with primary components $G_p$, then a  subgroup $F$ of $G$ is fully invariant in $G$ if, and only if, $F = \bigoplus_p F_p$, where each $F_p$ is fully invariant in $G_p$.
\end{corollary}

\begin{proof} The necessity follows immediately from Proposition \ref{dirsum}.

Conversely, if $F$ has the given form, then $F$ is fully invariant in $G$ as every endomorphism of $G$ acts componentwise, since there are no nonzero homomorphisms between different primary components of a group.
\end{proof}

Another consequence, stating it without proof, is the following one.

\begin{corollary} If $G=\bigoplus_{i\in I} G_i$ is a torsion-free group with $\{G_i\}_{i\in I}$ a rigid system of subgroups, then $F$ is fully invariant in $G$ if, and only if, $F=\bigoplus_{i\in I} F_i$, where $F_i=F\cap G_i$ is fully invariant in $G_i$.
\end{corollary}

Our next result is well-known (see \cite{DG}), but it will be of great use to us later when we discuss minimal inertia.

\begin{lemma}\label{gsz15} Suppose that $G = A \oplus B$ and $X$ is a fully invariant subgroup of $A$. Then, there is a subgroup $C$ of $B$ such that $X \oplus C$ is fully invariant in $G$.
\end{lemma}

\begin{proof} Set $C := \langle \delta(x) : x \in X, \  \delta \in \Hom(A, B)\rangle$. We claim that

\medskip

(i) $\gamma(C) \leq X$ for all $\gamma \in \Hom(B, A)$;

\medskip

(ii) $\beta(C) \leq C$ for all $\beta \in \End(B)$.

\medskip

Assuming for the moment that we have established these claims, consider the subgroup $X \oplus C$ of $G$. If $\Delta = \left(\begin{smallmatrix}
	\a& \g\\\d & \b  \end{smallmatrix}\right)$ is an arbitrary endomorphism of $G$ (with the usual conventions), then one finds that $$\Delta(X \oplus C) \leq (\a X + \g C) \oplus (\d X + \b C).$$ Clearly, $\a X \leq X$ by the full invariance of $X$ in $A$, and $\d X \leq C$ by the definition of $C$. The claims (i) and (ii) above then establish the full invariance of $X \oplus C$ in $G$, as wanted.

Now, to establish the first claim, note that if $c \in C$, then $c = \sum \delta_i(x_i)$ for some $x_i \in X, \ \delta_i:A \to B$. But, then $\gamma(c) = \gamma(\sum \delta_i(x_i)) = \sum \gamma\delta_i(x_i)$ and $\gamma\delta_i \in \End(A)$. Thus, $\gamma\delta_i \in X$ since the latter is fully invariant in $A$.

For the second claim, it suffices to note, using the same notation as above, that $\beta\gamma_i \in \Hom(A, B)$ so that $\beta(c) = \sum \beta \delta_i(x_i) \in C$ by definition, completing the arguments.	  	
\end{proof}

We now focus on $p$-groups for the moment and note the following plain but useful constructions.

\begin{example} If $X = \langle a\rangle \oplus \langle b\rangle$, where $a, b$ each have order $p^n$, for some $n$, and $F$ is fully invariant in $X$, then $F = p^iX$ for some $0 \leq i \leq n$.
\end{example}

\begin{proof} From Proposition~\ref{dirsum}, we deduce $$F = (F \cap \langle a\rangle) \oplus (F \cap \langle b\rangle) = p^i\langle a\rangle \oplus p^j\langle b\rangle$$ for some indices $i,j$. However, if we choose $\d: \langle a\rangle \to 	\langle b\rangle$ to be the map $a \mapsto b$ and $\g: \langle b\rangle \to \langle a\rangle$ to be the map $b \mapsto a$, then Proposition~\ref{ficonds} tells us that $\d(p^i\langle a\rangle) \leq p^j\langle b\rangle$, thus implying that $i \geq j$. Similarly, $\g(p^j\langle b\rangle) \leq p^i\langle a\rangle$, so that $j \geq i$. Thus, $i = j$ and $F$ is then precisely $p^iX$.
\end{proof}

In fact, an obvious variation of this argument gives the next useful statement.

\begin{proposition}\label{homocyclic} If $G$ is a homocyclic $p$-group of exponent $n$, then the fully invariant subgroups of $G$ are precisely the subgroups $p^iG \ (0 \leq i \leq n)$.
\end{proposition}

Notice that, we now can deduce immediately a necessary condition for a subgroup of a direct sum of cyclic groups to be fully invariant like this: If $G = \bigoplus\limits_{i= 1}^\infty B_i$, where for each $i$, $B_i = \bigoplus_{\l_i}\Z(p^i)$ (with $\l_i$ a cardinal), then if $F$ is fully invariant in $G$, it is of the form $$F = \bigoplus\limits_{i= 1}^\infty p^{n_i}B_i$$ for some $n_i \leq i$. We will discuss a sufficient condition later.

\subsection{Purity and full invariance}

Here our considerations pertain to some special cases including purity and full invariance.

\begin{proposition}\label{purenotfic} Let $G$ be a reduced $p$-group and $F$ a pure \fic \ subgroup of $G$, then $F$ is either trivial or the whole group $G$.
\end{proposition}

\begin{proof} We consider the fully invariant case first. Assume $F \neq \{0\}$, then it has a finite direct summand, $\langle x\rangle \ \neq \{0\}$. Note that $\langle x\rangle $ is then a bounded pure subgroup of $G$ since, by hypothesis, $F$ is pure in $G$. Hence $G$ decomposes as $G = \langle x\rangle \oplus G_1$, for some subgroup $G_1$ of $G$. Suppose, for a contradiction, that $F \neq G$, so that the quotient $G/F$ is non-zero. Choose an element $g_1 +F$ of order $p$ in $G/F$. Since $F$ is pure in $G$, there is an element $g \in G$ such that $g + F = g_1 +F$ and $g$ has order $p$. Note that $g \not\in F$ since $g_1 \not\in F$.

Now, define an endomorphism $\phi: G \to G$ by mapping $x \mapsto g$ and $G_1$ is annihilated by $\phi$. Observe that since $G$ has order at most that of $x$, this mapping is well defined. The full invariance of $F$ in $G$ implies that $g = \phi(x) \in F$, contrary to the choice of $g$. Thus, we conclude that $F = G$, as required.

In the case where $F$ is characteristic in $G$ and also pure in $G$, we utilize the same argument as above and produce the same mapping $\phi$, only here we restrict the domain of $\phi$ to the summand $\langle x\rangle$ where $G = \langle x\rangle \oplus G_1$. Now we define a mapping $\Delta : G \to G$ by
$\Delta = \left( \begin{smallmatrix}
	\a & 0 \\
	\d & \b
\end{smallmatrix} \right)$, where $\a = 1_{\langle x\rangle}, \b = 1_{G_1}$ and $\d = \phi$. The mapping $\Delta$
is invertible since it is triangular with units on the diagonal, so it represents an automorphism of $G$. The image under $\Delta$ of the element $(x, 0)$ is then  in $F$, so that $(x, \phi(x)) \in F$. However, this forces that $(0, \phi(x)) \in F$, yielding the desired contradiction that $g \in F$.
\end{proof}

When we leave torsion groups, the determination of all pure fully invariant subgroups of $G$ is essentially impossible; if $G$ is a torsion-free group with endomorphism ring isomorphic to $\mathbb{Z}$, then every subgroup and hence, in particular, every pure subgroup of $G$ is fully invariant. Since such groups exist which are of arbitrary finite rank, but also groups of arbitrary large cardinality exist with endomorphism ring isomorphic to $\mathbb{Z}$, then the resolution of the general problem is {\it not} possible. It does, however, make sense to look for some special classes of torsion-free groups, where it is possible to describe all the pure fully invariant subgroups of a group in the class. So, we come to the following new concept.

\begin{definition} We say that a group $G$ has the minimal pure invariance property (abbreviating it to m.p.i.p) if the only pure fully invariant subgroups of $G$ are the zero subgroup and $G$ itself.
\end{definition}

It follows at once from Proposition \ref{purenotfic} that reduced $p$-groups have minimal pure invariance. It is also immediate that torsion-free groups of rank 1 have m.p.i.p: indeed, if $0\neq H \leq _* G,$ then $r_0 (G) = r_0 (H) + r_0 (G/H).$ But if $H$ is pure in $G$ and $H\neq G,$ then $r_0 (G/H) \geq 1$, forcing $r_0 (H)=0,$ a contradiction.

The next most obvious class to consider is the class of homogeneous completely decomposable groups, i.e., groups of the form $G=\oplus_{i\in I} G_i$ (where the indexing set $I$ may be finite or infinite) and each $G_i$ is a rational group of the same type.

\medskip

Specifically, we establish the following.

\begin{proposition}\label{homcd} If $G$ is a homogeneous completely decomposable group, then $G$ always has m.p.i.p.
\end{proposition}

\begin{proof} Suppose $G$ is a completely decomposable group of type $t$. Therefore, $G= \oplus_{i\in I} G_i$ and each $G_i$ is of rank one and has type $t$. Now, if $0\neq H$ is fully invariant and pure in $G$, then
Proposition~\ref{dirsum} tells us that $H=\oplus_{i\in I} (H\cap G_i )$, where $ (H\cap G_i )$ is fully invariant in $G_i$. Note also that, as $G_i$ is pure in $G$ and the later is torsion-free, the intersection $H\cap G_i $ is also pure in $G$, and hence pure in $G_i$, and so, as observed above, each $H\cap G_i $ is $0$ or $G_i$.

Suppose now that there exist indices $i\neq j$ such that $H\cap G_i = \{ 0 \}$ and $H\cap G_j = G_j$. Thus, if $G= G_i \oplus G_j \oplus G'$, then since $G$ is homogeneous, the rank one components $G_i$ and $G_j$ are isomorphic, say $\varphi (G_j ) = G_i$. Extend $\varphi$ to an endomorphism $\psi$ of $G$ by mapping $G_i \oplus G'$ to zero, i.e., $\psi = \varphi \oplus 0$.

Furthermore, choose $0\neq h \in G_j \cap H$, so that $\psi (h) = \varphi (h) \neq 0$. Since $\varphi$ is an isomorphism, we derive $0\neq \varphi (h) \in G_i $ and, as $G_i \cap H = \{ 0 \}$, the element $\varphi(h)$ is not lying in $H$, thus arriving at a contradiction to the full invariance of $H$. Consequently, we conclude that either all the $H\cap G_i = G_i$ or all the $H\cap G_i = \{ 0 \}$, i.e., $H= \{ 0 \}$ or $H= G$ has m.p.i.p, as wanted.
\end{proof}

However, the above argument is readily modified to produce examples of torsion-free groups that are completely decomposable but are not m.p.i.p. An obvious example is to observe that if $G= \oplus_{i\in I} G_i$  is completely decomposable and the types $t_i$ of the $G_i$ are pairwise incomparable, then the endomorphism ring of  $G$ is just the ring direct product $\prod_{i \in I} \rm{End}(G_i )$ acting componentwise. Employing the argument in the proof of Proposition~\ref{homcd}, we infer that if $H$ is pure and fully invariant, then $H= \oplus_{i\in I} (H\cap G_i )$ and each $H\cap G_i = 0$ or $G_i$. Furthermore, any such decomposition of $H$ will be fully invariant in $G$, because of the componentwise action of $\rm{End}(G)$. So, in this case we do not get minimal pure invariance and thus we have established the following assertion.

\begin{proposition}\label{cdnotmpip} If $G= \oplus_{i\in I} G_i$ is completely decomposable and the types $t_i$ of $G_i$ are pairwise incomparable, then a pure fully invariant subgroup $H$ of $G$ has the form $H=\oplus_{i\in I} H_i$, where $H_i$ is a pure subgroup of $G_i$, and either $H=0$ or $H=G_i$.
\end{proposition}

Notice that the investigation of minimal pure invariance in other special cases of torsion-free and mixed groups may be an interesting exercise, which we leave to the interested reader.

\medskip

Our final standard result in this preliminary section is the promised characterization of fully invariant subgroups of a direct sum of cyclic $p$-groups -- see the discussion after Proposition \ref{homocyclic}. Its verification requires too complicated an argument for the current discussion; a full proof may be found in the paper by Benabdallah-Eisenstadt-Irwin-Poluianov \cite{BEIP}.

\begin{theorem}\label{fisigmacyclic} Let $B = \bigoplus B_k$, where each $B_k = \bigoplus \Z(p^k)$. Then, $L$ is a fully invariant subgroup of $B$ if, and only if, $L = \bigoplus p^{n_k}B_k$, where

(1) $n_k \leq k$ for all integers $k >0$;

(2) $n_k \leq n_{k+r}$ for all $k, r > 0$;

(3) $n_{k+r} \leq n_k + r$ for all $k, r > 0$.
\end{theorem}

\section{Commensurable Subgroups}\label{commen}

The notion of {\it commensurability} has an important role to play in the study of inertia as we shall see latter in the next section. The basic notion is really a generalization of the concept of a subgroup being of finite index in another subgroup.

\medskip

We begin with the following formal definition.

\begin{definition}
Let $G$ be a group, and let $H, K$ be subgroups of $G$. We say $H$ is commensurable with $K$, denoting this by $H\sim K$, if $H\cap K$ has finite index in both $H$ and $K$.
\end{definition}

Notice that, if the subgroups $H,K$ in the definition above have the property that $H \leq K$, then
it follows that $H$ is of finite index in $K$.

In the remainder of this section, we derive some simple properties of commensurability. We finish the section
with the statement and proof of a well-known result of Pierce on finite index subgroups of $p$-groups. Despite
its almost \lq folklore\rq \ status, it is not easy to find a published proof other than Pierce's original one,  which appears towards the end of his important 96 page article in \cite{Pi}.

\medskip

Before proceeding with the main tools, we need the following technicalities.

\begin{lemma}\label{1}
Let $A, B, C$ be subgroups of $G$ with $C\leq A.$ Then, the quotient-group $(A\cap B) / (C\cap B)$ is isomorphic to a subgroup of $A/C$.
\end{lemma}

\begin{proof}
It follows at once, because
	$$
	\frac{A\cap B}{C\cap B} = \frac{A\cap B}{A\cap C\cap B}\cong \frac{(A\cap B ) +C}{C} \leq \frac{A}{C},
	$$
as expected.
\end{proof}

Hereafter, in order to avoid difficulties in writing, we just put $|A/B|:=[A:B]$ for any group $A$ and its subgroup $B$.

\medskip

So, we come to the following.

\begin{proposition}\label{2}
The relation $\sim$ is an equivalence.
\end{proposition}

\begin{proof}
Note that, if $H\sim K$ and $K\sim L$, then Lemma \ref{1} works to get
	$$
	[H\cap K : H\cap K \cap L] \leq [K :  K \cap L] < \infty .
	$$
So, we have
	$$[H: H\cap K \cap L] = [H: H\cap K ] [H\cap K : H\cap K \cap L] <  \infty$$
and, therefore,
	$[H: H\cap L] \leq [H: H\cap K \cap L] <  \infty$.
	
Similarly, the index $[L: L\cap H]$ is finite and thus the operation $\sim$ is transitive, as claimed.
\end{proof}

The next technicality is simple, but useful.

\begin{lemma}\label{3}
Let $C\leq A$ be subgroups of a group $G$ and $N\leq G$. Then, the quotient $\frac{A+N}{C+N}$ is a homomorphic image of $\frac{A}{C}$.
\end{lemma}

\begin{proof}
By modular law $A\cap (C+N) = C+ (A\cap N)$. Now, we obtain
	$$
	\frac{A+N}{C+N} = \frac{(A+C)+N}{C+N} \cong \frac{A}{A\cap (C+N)} = \frac{A}{C+ (A\cap N)} .
	$$
But, it must be that
	$$
	\frac{A}{C+(A\cap N)} \cong \frac{\frac{A}{C}}{\frac{C + (A\cap N)}{C}},
	$$
which means that $\frac{A+N}{C+N}$ is a homomorphic image of $\frac{A}{C}$, as asserted.
\end{proof}

The following two necessary and sufficient conditions give us a suitable criteria for commensurability.

\begin{proposition}\label{4}
Let $A, B, C$ be subgroups of $G$ with $A\leq B$. Then, $A\sim B$ if, and only if, $A\cap C \sim B\cap C$ and $\frac{A+C}{C} \sim \frac{B+C}{C}$.
\end{proposition}

\begin{proof}
First, noticing that if $A\leq B$, then $A\sim B$ exactly when $B/A$ is finite, we consider the short-exact sequence
	$$
	0\longrightarrow \frac{A+ (B\cap C)}{A}\longrightarrow \frac{B}{A} \longrightarrow \frac{B}{A+ (B\cap C)} \longrightarrow 0.
	$$
We know
	$$
	\frac{A+ (B\cap C)}{A} \cong \frac{B\cap C}{A\cap B\cap C} = \frac{B\cap C}{A\cap C},
	$$
and using modularity plus the fact that $A\leq B$, we infer that
	$$
	\frac{B}{A+ (B\cap C)} = \frac{B}{B\cap (A+C)}.
	$$
Therefore,
	$$
	\frac{B}{A+ (B\cap C)} = \frac{B}{B\cap (A+C)} \cong \frac{(A+C)+B}{A+C} = \frac{B+C}{A+C} ,
	$$
and
	$$
	\frac{B+C}{A+C}\cong \frac{(B+C)/C}{(A+C)/C},
	$$
which means that the above short-exact sequence can be viewed as
	$$
	0 \longrightarrow \frac{B\cap C}{A\cap C} \longrightarrow \frac{B}{A}\longrightarrow \frac{B+C}{A+C} \cong
	\frac{(B+C)/C}{(A+C)/C} \longrightarrow 0.
	$$
Now, if $(A\cap C) \sim (B\cap C)$ and $\frac{A+C}{C} \sim \frac{B+C}{C}$, then because of $A\cap C \leq B\cap C$
and $\frac{A+C}{C} \leq \frac{B+C}{C}$, both the quotients $\frac{B\cap C}{A\cap C}$ and
	$\frac{(B+C)/C}{(A+C)/C} $ are finite. Hence, $B/A$ is finite and thus $A\sim B$.
	
For the converse, assume $A\sim B$, so that $B/A$ is finite. We know with the aid of Lemma~\ref{1} that
	$$\frac{B\cap C}{A\cap C} \cong \frac{A+(B\cap C)}{A}$$ is isomorphic to a subgroup of $B/A$, and
hence it is finite giving $A\cap C \sim B\cap C$. Also, with Lemma \ref{3} at hand, it must be that
	$$
	\frac{(B+C)/C}{(A+C)/C} \cong \frac{B+C}{A+C},
	$$
is a homomorphic image of $B/A$, whence it is finite. Thus, $\frac{A+C}{C} \sim \frac{B+C}{C}$ since
	$A+C \leq B+C$, as suspected.
\end{proof}

\begin{lemma}\label{5}
If $f: G\longrightarrow H$ is a homomorphism with kernel $K$, then for any subgroups $A, B$ of a group $G$ we have $A\sim B$ if, and only if, $A\cap K \sim B\cap K$ and $f(A) \sim f(B)$.
\end{lemma}

\begin{proof}
Observing that $$f(A) \cong \frac{A}{A\cap K} \cong \frac{A+K}{K}, ~ f(B) \cong \frac{B}{B\cap K} \cong \frac{B+K}{K},$$ Proposition \ref{4} applies to get the equivalence.
\end{proof}

The following criterion is helpful as well.

\begin{proposition}\label{6}
Let $G$ be a $p-$group, $A, B \leq G$, and $n\leq \omega$ is an integer. Then, $A\sim B$ if, and only if, $A[p^n]\sim B[p^n]$ and $p^n A\sim p^n B$.
\end{proposition}

\begin{proof}
Just apply Lemma \ref{5} such that $f: G\longrightarrow G$ with $f(g)=p^n g$.
\end{proof}

Our next statement is often referred to as {\it Pierce's Lemma} and appeared as Lemma 16.5 in \cite{Pi}.

\begin{lemma}\label{P}
Let $G$ be a $p$-group. Suppose that $H$ is a subgroup of finite index in $G$. Then, $H$ contains a subgroup $K$ such that $K$ is a direct summand of $G$ and $G/K$ is finite.
\end{lemma}

\begin{proof}
The proof is by induction on order of the factor-group $G/H$. The basic step of the induction is the case in which $G/H$ is cyclic of order $p$. In that situation
	
	\[
	pG \subseteq H \subseteq G.
	\]
	
Now, choose $x$ to be an element of minimal order $p^{k}$ in $G\setminus H$. We first intend to show that $p^{k-1}x$ has finite height in $G$. In fact, if $h(p^{k-1}x)>k-1$, then there is an element $y\in G$ such that
	
	\[
	p^{k-1}x=p^{k}y.
	\]
	
Then, $py\in G[p]\subseteq H$, so that $z=x-py\not\in H$. However,
	
	\[
	p^{k-1}z=0,
	\]
	
\noindent which contradicts the minimality of $k$. Therefore, $p^{k-1}x$ has finite height in $G$, as desired.
	
It thus follows that every non-zero element of $\langle x\rangle$ has finite height in $G$. Consequently, every non-zero element of $\langle x\rangle\cap H=[px]$ has finite height in $H$. Therefore, it is possible to write
	
	\[
	H=K\oplus N,
	\]
	
\noindent where $N$ is finite and $\langle x\rangle\cap H\subseteq N$ (see \cite[Corollary 5.2.7]{F}).
	
Setting $M:=\langle N,x\rangle$, then $M$ is finite. We now wish to show that
	
	\[
	G=K\oplus M.
	\]
	
To that end, evidently,
	
	\[
	K+M=K+N+\langle x\rangle
	=H+\langle x\rangle
	=G.
	\]
	
Moreover, via the modular law,
	
	\[
	K\cap M
	=
	K\cap H\cap M
	=
	K\cap (N+\langle x\rangle)\cap H
	=
	K\cap\bigl(N+(\langle x\rangle\cap H)\bigr)
	=
	K\cap N
	=
	0,
	\]
as wanted. This establishes the basic step of our induction.
	
Furthermore, suppose that the theorem is true for all subgroups of index $\leq p^n$. Letting $G/H$ to have order $p^{n+1}$, we choose a subgroup $H_1$ of $G$ such that $G \supseteq H_1 \supseteq H$ and $H_1/H$ has order $p$. With the induction hypothesis in mind, there exists a subgroup $K_1 \subseteq H_1$ with the properties that $K_1$ is a direct summand of $G_1$ and $G/K_1$ is finite. If $K_1 \subseteq H$, put $K:=K_1$. Suppose that $K_1 \nsubseteq H$. Then,
	
	\[
	0\neq K_1/(K_1\cap H)
	\cong
	(K_1+H)/H
	\subseteq
	H_1/H.
	\]
	
Thus, $K_1/K_1\cap H$ has order $p$. It follows from the initial verification of our induction procedure that there is a subgroup $K$ of $K_1\cap H$ such that $K$ is a direct summand of $K_1$ and $K_1/K$ is finite. So, in both cases, $K\subseteq H$, $K$ is a direct summand of $G$, and $G/K$ is finite, thus concluding the full induction, as required.
\end{proof}

\begin{lemma}\label{8}
Let $G=F_1 \oplus C_1 = F_2 \oplus C_2$ be two decompositions of a $p-$group $G$ with both $F_1 , F_2$ finite. Then,
	$C_1 = F'_1 \oplus C$ and $C_2 = F'_2 \oplus C$ with $F'_1 , F'_2$ both finite.
\end{lemma}

\begin{proof}
Employ Lemma \ref{P} for $G$, and let $H:=C_1 \cap C_2$ noting that $\frac{G}{H}=\frac{G}{C_1 \cap C_2}$, that is isomorphic to a subgroup of $$\frac{G}{C_1} \oplus \frac{G}{C_2} \cong F_1 \oplus F_2,$$ is necessarily finite. Therefore, one can write that $G=F\oplus C$ with $F$ finite and $C_1 \cap C_2 = (F \cap C_1 \cap C_2 ) \oplus C$. This means $C$ is a direct summand of $G$ which is contained in both $C_1$ and $C_2$, so that $C$ is a direct summand of both $C_1$ and $C_2$, as needed.
\end{proof}

We close this section with the following necessary and sufficient condition.

\begin{proposition}\label{9}
Let $G$ be a $p$-group and $H, K \leq G$. Then, $H\sim K$ if, and only if, $H=F\oplus C, K= F' \oplus C$, where $F, F'$ are finite.
\end{proposition}

\begin{proof}
Since $H\sim K$, both $\frac{H}{H\cap K}$ and $\frac{K}{H\cap K}$ are then finite. But, because $$\frac{H}{H\cap K}\cong \frac{H+K}{K}$$ is also finite, Lemma \ref{P} leads to
	\begin{equation}
		\label{e1}
		H+K=F_1 \oplus C_1,
	\end{equation}
with $F_1$ finite and $K= (F_1 \cap K ) \oplus C_1$.
	
By a reason of similarity, $$\frac{K}{H\cap K}\cong \frac{H+K}{H}$$ is finite and again Lemma \ref{P} guarantees that we may write
	\begin{equation}
		\label{e2}
		H+K=F_2 \oplus C_2 ,
	\end{equation}
with $F_2$ finite and $H=(H \cap F_2 ) \oplus C_2$.
	
Now, combining points (1) and (2) with Lemma \ref{8}, we deduce $C_1 = F'_1 \oplus C$ and $C_2 = F'_2 \oplus C$, where both $F'_1$ and $F'_2$ are finite. This automatically assures that
	$$H= (H \cap F_2 ) \oplus C_2 = (H \cap F_2 ) \oplus F'_2 \oplus C,$$
	$$K= (K \cap F_1 ) \oplus C_1 = (K \cap F_1 ) \oplus F'_1 \oplus C,$$ leading to the former statement, as promised.
\end{proof}

\section{Properties of Inert Subgroups}\label{IS}

In this section, we develop some properties of fully inert and characteristically inert subgroups of a reduced group.	 
\medskip

Recall the definitions of fully and characteristically inert introduced in Section \ref{intro}.

\begin{definition}\label{def1}
A subgroup $H$ of a group $G$ is said to be {\it fully inert} in $G$ if, for all endomorphisms $\varphi$ of $G$,
	$\dfrac{H+\varphi(H)}{H}$ is finite, whereas $H$ is said to be {\it characteristically inert} in $G$ if
	$\dfrac{H+\alpha(H)}{H}$ is finite for all automorphisms $\alpha$ of $G$.
\end{definition}

By analogy with our notation for the set of all fully invariant (resp., characteristic) subgroups of a group $G$, we denote the set of all fully inert (resp., characteristically inert) subgroups of $G$ by $\mathcal{FI}(G)$ ($\mathcal{CI}(G)$).

\begin{example}\label{exam1}
\item[(1)] It follows immediately from the definitions that a fully invariant subgroup $H$ of $G$ is fully inert in $G$ and a characteristic subgroup $K$ of $G$ is characteristically inert in $G$.
	
\item[(2)] A finite subgroup $H$ of $G$ is both fully and characteristically inert in $G$, because, if $H$ is finite, $\varphi(H)$ is finite for all endomorphisms $\varphi$ of $G$.
	
\item[(3)] A finite index subgroup $H$ of $G$ is both fully and characteristically inert in $G$, because, if $\varphi \in {\rm End}(G)$, then $\dfrac{H+\varphi(H)}{H}$ is a subgroup of a finite group $\dfrac{G}{H}$ and hence $\left|\dfrac{H+\varphi(H)}{H}\right|<\infty$.
\end{example}
\medskip

So, we can think of fully inert and characteristically inert subgroups of $G$ as generalizations of finite, finite index and fully invariant (characteristic) subgroups of $G$. We have already noted  in Section 2  the inclusion $\mathcal{F}(G) \subsetneq \mathcal{C}(G)$; clearly $\mathcal{FI}(G) \subseteq \mathcal{CI}(G)$ always. That $\mathcal{FI}(G) \subsetneq \mathcal{CI}(G)$ is fulfilled for some group $G$ is trickier; we will come back to it later.

Note that there is a weak connection between full (characteristic) inertia and commensurability: one of the two requirements that $H\sim\varphi(H)$ is satisfied $[\dfrac{H+\varphi(H)}{H}$ is finite$]$, but if we wanted to include the second requirement this would force $\dfrac{H+\varphi(H)}{\varphi(H)}$ to be finite, which will mean that $H \cap \varphi(H)$ would necessarily be of finite index in $H$ - far too strong a requirement for a useful notion.

\medskip

Our first two results are very straightforward and can be obtained from the following well-known result (compare also with Lemmas~\ref{1} and \ref{3}).

\begin{proposition}\label{lemma1} If $C \leq A $ are subgroups of the group $G$ and $N\leq G$, then
	
(i) the quotient $(A+N)/(C+N)$ is a homomorphic image of $A/C$;
	
(ii) the quotient $(A \cap N)/(C \cap N)$ is isomorphic to a subgroup of $A/C$.
\end{proposition}

We focus initially on full inertia.

\begin{proposition}\label{*1}
If $H, K$ are fully inert subgroups of $G$, then $H + K$ is fully inert in $G$.
\end{proposition}

\begin{proof} For any endomorphism $\varphi$ of $G$, we know $$((H + K) + \varphi(H + K))/(H + K) \leq ((H + \varphi(H)) + (K + \varphi(K))/(H + K).$$
Set $A := (H + \varphi(H)), N :=  (K + \varphi(K))$ so that the final term in the displayed equation is $(A +N)/(H + K)$. However, we also have the short-exact sequence
	$$0 \to (H +N)/(H + K) \to (A + N)/(H + K) \to (A + N)/(H + N) \to 0.$$
Applying Lemma \ref{3} to the second and fourth terms of the exact sequence and using the fact that $H, K$ are fully inert, we see that these two terms are finite and thus the central term is also finite, as required. \end{proof}

\begin{proposition}\label{*2}
If $H$ is fully inert in $G$ and $K$ is fully invariant in $G$, then $H \cap K$ is fully inert in $G$.
\end{proposition}

\begin{proof} This follows from the fact that, for any endomorphism $\varphi$ of $G$, we have $\varphi(H \cap K) \leq \varphi(H) \cap K$ and so
	$$((H \cap K) + \varphi(H \cap K))/(H \cap K) \leq ((H \cap K) + (K \cap \varphi(H))/(H \cap K) \cong$$
	$$((K \cap \varphi(H))/(K \cap \varphi(H) \cap H),$$
as the conclusion now follows from an application of Lemma \ref{1}.
\end{proof}

We can now deduce a useful consequence when dealing with $p$-groups.

\begin{corollary}\label{socles} If $G$ is a $p$-group and $H$ is a fully inert subgroup of $G$, then
	
(i) $H[p^n]$ is fully inert for any integer $n$;
	
(ii) $H + p^n G$ and $H + G[p^n]$ are both fully inert in $G$.
\end{corollary} 	

\begin{proof} (i) Take $K = G[p^n]$, which is fully invariant in $G$ and apply Proposition \ref{*2}, noting that $H[p^n] = H \cap G[p^n]$.
	
To establish (ii) observe that both $p^nG$ and $G[p^n]$ are fully invariant, and hence fully inert in $G$, and the claim then follows from Proposition \ref{*1}. 	
\end{proof} 	

\begin{proposition}\label{*3}
If $H$ is fully inert in the $p$-group $G$, then $p^nH$ is fully inert in $G$.
\end{proposition}

\begin{proof} This implication follows immediately from the observation that in a $p$-group $G$, multiplication by $p^n$ induces a surjection from $(H + \varphi(H))/H$ onto $(p^nH+ \varphi(p^nH))/p^nH$ for any endomorphism $\varphi$ of $G$.  	
\end{proof}

There is another situation in which we can get information about certain subgroups of a fully inert subgroup being fully inert themselves. Our next result does not require the groups to be $p$-groups.

\begin{proposition}\label{extending} If $A$ is a subgroup of the group $G$ which has the property that every endomorphism of $A$ extends to an endomorphism of $G$, then if $H$ is fully inert in $G$, the subgroup $H \cap A$ is fully inert in $A$.
\end{proposition}

\begin{proof} Consider the subgroup $H \cap A \leq A$ and let $\psi$ be an arbitrary endomorphism of $A$. Then, there is an endomorphism, $\varphi$ say, with $\varphi\upharpoonright_A = \psi$. Now, $$(H \cap A) + \psi(H \cap A) \leq [H + \varphi(H)] \cap A,$$ so $$ ((H \cap A) + \psi(H \cap A))/(H \cap A) \leq ([H + \varphi(H)] \cap A)/(H \cap A)$$ and the latter is isomorphic to a subgroup of $(H + \varphi(H))/H$ in conjunction with Proposition \ref{lemma1}. By hypothesis, $H$ is fully inert in $G$, so $(H + \varphi(H))/H$ is finite, whence $ ((H \cap A) + \psi(H \cap A))$ is also finite and $H \cap A$ is fully inert in $A$, as needed.
\end{proof}

The most obvious type of subgroup satisfying the above extending property is a direct summand. For such groups, we can say somewhat more.

\begin{proposition}\label{summands} If $G = A \oplus B$ and $H$ is fully inert in $G$, then $H \cap A$ is fully inert in $A$, $H \cap B$ is fully inert in $B$ and furthermore, $(H \cap A) \oplus (H \cap B)$ is of finite index in $H$.
\end{proposition}

\begin{proof} The statements about $H \cap A, H \cap B$ follow immediately from Proposition \ref{extending}. Let $\pi_A, \pi_B$ denote the canonical projections of $G$ onto $A, B$ respectively. Since $H$ is fully inert in $G$, $(H +\pi_A(H))/H$ and $(H +\pi_B(H))/H$ are both finite. Since $\pi_A + \pi_B = 1_G$, we have that $$H \leq \pi_A(H) + \pi_B(H) = \pi_A(H) \oplus \pi_B(H).$$ Hence,
	$$H/((H \cap \pi_A(H)) \oplus (H \cap \pi_B(H))) \leq$$ $$(\pi_A(H) \oplus \pi_B(H))/((H \cap \pi_A(H)) \oplus (H \cap \pi_B(H))),$$ which is clearly finite. Finally, note that $H \cap \pi_A(H) \leq H \cap A$ since certainly $\pi_A(H) \leq A$, while if $x \in H \cap A$, then $\pi_A(x) = x \in H \cap \pi_A(H)$ and so we have equality $H \cap A = H \cap \pi_A(H)$. A similar argument holds for $B$, and so the assertion now follows.	
\end{proof}

It is possible to extend the last result to situations where there are mappings between the summands.

\begin{proposition} Suppose $G = A \oplus B$ and $H$ is fully inert in $G$. If $\alpha: B \to A$ is an arbitrary homomorphism, then $(H \cap A) \sim (H \cap A) + \alpha(H \cap B)$.
\end{proposition}

\begin{proof} Let $\Delta$ be an endomorphism of $G = A \oplus B$ represented by the matrix \[ \begin{pmatrix} 0 & \alpha \\ 0 & 1_B \end{pmatrix}. \] Since $H$ is fully inert in $G$, the quotient $(H + \Delta(H))/H$ is finite. We also know from Proposition \ref{summands} that the quotient $H/[(H \cap A) \oplus (H \cap B)]$ is finite. Now,
	$$(H + \Delta(H))/[(H \cap A) \oplus (H \cap B)]/H/[(H \cap A) \oplus (H \cap B)] \cong (H + \Delta(H))/H$$
is finite, and so we conclude that $(H + \Delta(H))/[(H \cap A) \oplus (H \cap B)]$ is finite too. However, $$H + \Delta(H) \geq [(H \cap A) \oplus (H \cap B)]+ \Delta[(H \cap A) \oplus (H \cap B)]$$ and the final term above is just, on doing the matrix multiplication, $[(H \cap A) + \alpha(H \cap B)] \oplus (H \cap B)$. Thus, one calculates that $$([(H \cap A) + \alpha(H \cap B)] \oplus (H \cap B))/((H \cap A) \oplus (H \cap B))$$ is finite, and we finally conclude that $(H \cap A) \sim ((H \cap A) + \alpha(H \cap B))$.
\end{proof}

We will see later, in Proposition \ref{prop.3} listed below, that if $H_1, H_2$ are commensurable subgroups of a group $G$, then $H_1$ fully inert in $G$ implies that $H_2$ is also fully inert in $G$. The following statement now arises naturally in this context.

\begin{proposition} Let $A=B\oplus F$, where $F$ is finite, and suppose that $X$ is fully inert in $B$. Then, $X$ and $X\oplus F$ are fully inert in $A$.
\end{proposition}

\begin{proof} We break our arguments into two parts as follows:
	
\textit{1. $X$ is fully inert in $A$}: Let $\varphi\in\operatorname{End}(A)$ and $\pi:A=B\oplus F\longrightarrow B$ be the natural projection onto $B$. Define $\psi:=\pi\circ\varphi|_B$. Thus, $\psi\in\operatorname{End}(B)$. Since $X$ is fully inert in $B$, it must be that $\left(X+\psi(X)\right)/X$ is finite. Moreover, for each $x\in X \subseteq B$, we have $\varphi (x) = \psi (x) + f_x$ for some $f_x \in F$, which gives $X+ \varphi (X) \subseteq X + \psi (X) +F$ and, therefore,
	$$
	\frac{X+ \varphi (X)}{X} \leq \frac{X + \psi (X) +F}{X} \leq \frac{X + \psi (X)}{X} + \frac{F+X}{X},
	$$
that means $X$ is fully inert in $A$.
	
\textit{2. $X\oplus F$ is fully inert in $A$}: Let $Y = X \oplus F$, $\varphi \in \operatorname{End}(A)$, $\pi_B : A \longrightarrow B$ and $\psi = \pi_B \circ \varphi\big|_B$ as in point 1. Now, define
	$$
	\Theta : \frac{Y + \varphi(Y)}{Y} \longrightarrow \frac{\pi_B(Y+\varphi(Y))}{\pi_B(Y)},
	$$
	$$
	\Theta(a+Y) = \pi_B(a) + \pi_B(Y).
	$$
It is easy to check that $\Theta$ is a well-defined map. Moreover, if $\pi_B(a) \in \pi_B(Y)$, then $\pi_B(a) = \pi_B(y)$ for some $y\in Y$. So, $\pi_B(a-y) = 0$ and $a-y \in \ker \pi_B = F$. Hence, $ a - y \in F \subseteq Y $ which suggests $ a-y \in Y $ and $ a \in Y$. Consequently, $\Theta$ is injective and $\frac{Y+\varphi(Y)}{Y} $ is isomorphic to a subgroup of $\frac{\pi_B(Y+\varphi(Y))}{\pi_B(Y)}$. But,
	$$
	\pi_B(Y) = \pi_B(X \oplus F) = \pi_B(X) \oplus \pi_B(F) = X,
	$$
and
	\[
	\pi_B\big(Y+\varphi(Y)\big) \;\le\; \pi_B\big(X \oplus F + \varphi(X) + \varphi(F)\big)
	= X + \underbrace{\pi_B(\varphi(X))}_{=\,\psi(X)} + \underbrace{\pi_B(\varphi(F))}_{\text{finite}}.
	\]
This reaches that
	\[
	\frac{\pi_B(Y+\varphi(Y))}{\pi_B(Y)} \;\le\; \frac{X + \psi(X) + \pi_B(\varphi(F))}{X}
	\;\le\; \underbrace{\frac{X+\psi(X)}{X}}_{\text{finite}} + \underbrace{\frac{X+\pi_B(\varphi(F))}{X}}_{\text{finite}}.
	\]
So, $\dfrac{Y+\varphi(Y)}{Y}$ is finite and $X\oplus F$ is fully inert in $A$, as expected.
\end{proof}

A key property of full inertia is contained in our next assertion.

\begin{proposition}\label{prop.2}
Suppose $H_1 \le H_2$ are subgroups of $G$ with $\dfrac{H_2}{H_1}$ finite. Then, $H_1$ is fully inert in $G$ if, and only if, $H_2$ is fully inert in $G$.
\end{proposition}

\begin{proof}
Let $\varphi \in \rm{End}(G)$. If $H_2$ is fully inert, then $\dfrac{H_2+\varphi(H_2)}{H_2}$ is finite. Moreover,
	$$
	H_1 + \varphi(H_1) \le H_2 + \varphi(H_2),
	$$ which amounts
	$$\big[H_1+\varphi(H_1):H_1\big] \le \big[H_2+\varphi(H_2):H_1\big]
	= \big[H_2+\varphi(H_2):H_2\big]\big[H_2:H_1\big] < \infty ,$$
whence
	$ \frac{H_1+\varphi(H_1)}{H_1} \text{is finite}.
	$

Conversely, because $[H_2:H_1] < \infty$, we derive $[\varphi(H_2):\varphi(H_1)] < \infty $. Now, consider the surjective map
	$$
	\frac{H_2}{H_1} \times \frac{\varphi(H_2)}{\varphi(H_1)} \twoheadrightarrow \frac{H_2+\varphi(H_2)}{H_1+\varphi(H_1)},
	$$
	$$
	(h_2+H_1,\; \varphi(h_2')+\varphi(H_1)) \longmapsto h_2 + \varphi(h_2') + H_1 + \varphi(H_1).
	$$
Because $\left|\dfrac{H_2}{H_1}\right|$ and $\left|\dfrac{\varphi(H_2)}{\varphi(H_1)}\right|$ are finite, we yield
	\[
	\left|\frac{H_2+\varphi(H_2)}{H_1+\varphi(H_1)}\right| < \infty.
	\]
Now, consider the sequence
	\[
	0 \longrightarrow \frac{H_1+\varphi(H_1)}{H_1} \longrightarrow \frac{H_2+\varphi(H_2)}{H_1} \longrightarrow \frac{H_2+\varphi(H_2)}{H_1+\varphi(H_1)} \longrightarrow 0,
	\]
and, therefore,
	$$
	\left|\frac{H_2+\varphi(H_2)}{H_1}\right| = \left(\underbrace{\left|\frac{H_1+\varphi(H_1)}{H_1}\right|}_{<\infty} \times \underbrace{\left|\frac{H_2+\varphi(H_2)}{H_1+\varphi(H_1)}\right|}_{<\infty}\right) < \infty.
	$$
This shows
	$$
	\left|\frac{H_2+\varphi(H_2)}{H_2}\right| = \frac{\left|\dfrac{H_2+\varphi(H_2)}{H_1}\right|}{\left|\dfrac{H_2}{H_1}\right|} < \infty,
	$$
as asked.
\end{proof}

The importance of Proposition \ref{prop.2} is probably highlighted in the next two results.

\begin{proposition}\label{prop.3}
If $H_1$ and $H_2$ are commensurable subgroups of $G$, then $H_1$ is fully inert in $G$ if, and only if, $H_1 \cap H_2$ is fully inert in $G$ if, and only if, $H_2$ is fully inert in $G$.
\end{proposition}

\begin{proof}
As $H_1 \cap H_2 \le H_1$ and $[H_1 : H_1\cap H_2] < \infty$, invoking Proposition \ref{prop.2}, we infer $H_1$ is fully inert in $G$ exactly when $H_1\cap H_2$ is fully inert in $G$. Moreover, with $[H_2 : H_1\cap H_2] < \infty$ and $H_1\cap H_2 \le H_2$ in mind, similarly activating Proposition \ref{prop.2} leads to $H_2$ is fully inert in $G$ precisely when $H_1\cap H_2$ is fully inert in $G$, and these complete the proof.
\end{proof}

\begin{proposition}\label{prop.4}
If $H$ is commensurable with some fully invariant subgroup of $G$, then $H$ is fully inert in $G$.
\end{proposition}

\begin{proof}
Let $K$ be a fully invariant subgroup of $G$ which is commensurable with $H$. Then, because of the inclusion $\mathcal{F}(G) \subseteq \mathcal{FI}(G)$, $K$ is fully inert. Now, this observation in combination with Proposition \ref{prop.3} shows us that $H$ is fully inert in $G$.
\end{proof}

This assertion is not completely unexpected: indeed, if $G$ were a $p$-group with $p \neq 2$, then multiplication by $2$ is an automorphism of $G$, and we know from Kaplansky's work \cite{Kap} that if $G$ were transitive, then $\mathcal{C}(G) = \mathcal{F}(G)$.

\subsection{Characteristically Inert Subgroups}\label{CIS}

We have already seen that characteristic subgroups of a direct sum $A \oplus B$ are surely more difficult to deal with than fully invariant subgroups. Not surprisingly, characteristically inert subgroups present similar problems and only become amenable with similar additional hypotheses. Certain properties of characteristically inert subgroups similar to these of fully inert subgroups as presented above, also remain valid. In particular, it is easy to show that if a subgroup $H$ is commensurable with a characteristic subgroup, then it is characteristically inert.

\medskip

For other related studies of full and characteristic inertness, we refer to \cite{ChDa} as well.

\medskip

Our main result in this area is the following one.

\begin{proposition}\label{charinertsub}
Let $G = A \oplus B$, and assume that $C$ is characteristically inert in $G$. Then:
	
(i) $C \cap A, \ C \cap B$ are characteristically inert in $A, B$, respectively;
	
(ii) If the identity $1_A$ of $A$ is the sum of two automorphisms (in particular, if $2.1_A$ is a unit of $\End(A)$), then $C \sim (C \cap A) \oplus (C \cap B)$;
	
(iii) If $\pi: G \to A$ is the canonical projection of $G$ onto $A$ and $f$ is any homomorphism $f: A \to B$, then $$C \sim C + f\pi(C) \sim C + f(C \cap A).$$
\end{proposition}

\begin{proof} Part (i) follows from from a similar argument to that given in Proposition \ref{extending}. \\
For part (ii), write $1_A = \alpha_1 + \alpha_2$, where $\alpha_1, \alpha_2$ are automorphisms of $A$. Define matrices $\Delta = \Delta_1 + \Delta_2$ by setting
	$\Delta_1 := \begin{pmatrix} \alpha_1 & 0 \\ 0 & 1_B \end{pmatrix}$ and
	$\Delta_2 := \begin{pmatrix} \alpha_2 & 0 \\ 0 & 1_B \end{pmatrix}$; whence,
	$\Delta = \begin{pmatrix} 1_A & 0 \\ 0 & 2.1_B \end{pmatrix}$.
Then, one sees that $C + \Delta(C) = [C + \Delta_1(C)] + [C + \Delta_2(C)]$ giving the quotient
	\[
	(C + \Delta(C))/C = \bigl([C + \Delta_1(C)] + [C + \Delta_2(C)]\bigr)/(C + C);
	\]
and since the displayed term is an homomorphic image of the direct sum
	$[C + \Delta_1(C)]/C \oplus [C + \Delta_2(C)]/C$, it is finite as $\Delta_1, \Delta_2$ are automorphisms of $G$ and $C$ is characteristically inert in $G$.
	
We assert now that $C + \Delta(C) = C + \pi_A(C) = C + \pi_B(C)$ holds, where $\pi_A, \pi_B$ are the canonic projections of $G$ onto $A, B$, respectively. Suppose, for the moment, that we have established this claim. Then,
	\[
	(C + \Delta(C))/C = (C + \pi_A(C))/C \cong \pi_A(C)/(C \cap \pi_A(C))
	\]
is finite; similarly, $\pi_B(C)/(C \cap \pi_B(C))$ is finite too.
	
Next, one observes that $C \le \pi_A(C) \oplus \pi_B(C)$, $C \cap A = C \cap \pi_A(C)$, $C \cap B = C \cap \pi_B(C)$, and so we have
	\[
	C/((C \cap A) \oplus (C \cap B)) \le \pi_A(C)/(C \cap \pi_A(C)) \oplus \pi_B(C)/(C \cap \pi_B(C))
	\]
is finite giving $C \sim (C \cap A) \oplus (C \cap B)$. Thus, to complete the proof, it suffices to establish the claim quoted above.
	
In fact, to establish the desired claim, observe that if $x \in \pi_A(C)$, then $x = (a, 0)$ for some $(a, b) \in C$, and thus $$(a, 0) = 2(a, b) - (a, 2b) \in C + \Delta(C)$$ as $\Delta((a, b)) = (a, 2b)$. On the other hand, if $y \in \Delta(C)$, then $y = (a, 2b)$ for some $(a, b) \in C$. Hence, $y = 2(a, b) - (a, 0) \in C + \pi_A(C)$. So, we perceive
	\[
	C + \pi_A(C) \le C + \Delta(C) \le C + \pi_A(C)
	\]
obtaining the wanted equality. A similar argument establishes that $C + \Delta(C) = C + \pi_B(C)$.
	
For part (iii), set $\alpha := \begin{pmatrix} 1 & 0 \\ f & 1 \end{pmatrix} \in \operatorname{Aut}(G)$, so that $$C \sim C + \alpha(C) = C + f\pi(C).$$ Since $C \cap A \le \pi(C)$, we get that $f(C \cap A) \le f\pi(C)$, and hence $$C + f(C \cap A) \le C + f\pi(C),$$ guaranteeing us the desired relation $C \sim C + f(C \cap A)$, and so completing the whole proof.
\end{proof}	

Our next statement is an example, promised earlier, of a $p$-group $G$ such that $G$ has a subgroup $H$ which is characteristically inert in $G$, but $H$ is not fully inert in $G$. The example requires the use of a sophisticated realization theorem of Corner \cite{Co}.

\begin{example}\label{cinotfi}
There is a a reduced $p$-group $G$ such that $\mathcal{FI}(G) \subsetneq \mathcal{CI}(G)$. Equivalently, $G$ has a subgroup $H$ which is characteristically inert in $G$, but $H$ is not fully inert in $G$.
\end{example}

\begin{proof} We will use the idea presented in \cite{CDG}. To substantiate this, let $H$ be a countably infinite elementary $p$-group
	\[
	H := \langle e_1 \rangle \oplus \langle e_2 \rangle \oplus \cdots,
	\]
and let $X$ be the subgroup
	\[
	X := \langle e_1 \rangle \oplus \langle e_3 \rangle \oplus \langle e_5 \rangle \oplus \cdots .
	\]
Next, let $\varphi$ be the standard Bernoulli shift on $H$, i.e., $\varphi : e_i \mapsto e_{i+1}$. Note that $\varphi(X) + X = H$. Then, if $I$ is the subring of $\operatorname{End}(H)$ generated by $1_H$ and $\varphi$,
we can construct $I$ in the traditional manner as the polynomial ring $F[\varphi]$, where $F$ is the Galois field of $p$ elements.
	
By Corner's realization result \cite[Theorem 6.1]{Co}, there is a group $G$ such that $p^{\omega}G = H$ and $\operatorname{End} G$ acts on $H$ as $I$, while $\operatorname{Aut} (G)$ acts on $H$ as the group of units of $I$; notice that the latter is just the set $F \setminus \{0\}$. Thus, the subgroup $X$, like every subgroup of $H$, is characteristic in $H = p^{\omega}G$, whence $X$ is characteristic in $G$ and so $X$ is certainly characteristically inert in $G$. However, $X$ is not fully inert in $G$ since
	\[
	\frac{X + \varphi(X)}{X} = \frac{H}{X} \cong \langle e_2 \rangle \oplus \langle e_4 \rangle \oplus \cdots
	\]
is infinite, as asked.
\end{proof}

An issue that will be of major importance relates to whether or not the additive subgroup generated by the automorphism group of $G$ equals the endomorphism group of $G$, i.e., if $\varphi \in \operatorname{End}(G)$, there exist automorphisms $\alpha_1, \dots, \alpha_n$ such that
\[
\varphi = \alpha_1 + \cdots + \alpha_n.
\]
(Here we do not require $n$ to be fixed, just that we have a finite number of automorphisms for each endomorphism.)

\begin{proposition}\label{prop.1}
If $G$ is a group and $\operatorname{Aut}(G)$ additively generates $\operatorname{End}(G)$, then
	\begin{enumerate}
		\item[(i)] $\mathcal{C}(G) = \mathcal{F}(G)$;
		\item[(ii)] $\mathcal{CI}(G) = \mathcal{FI}(G)$.
	\end{enumerate}
\end{proposition}

\begin{proof}
(i) Let $\varphi \in \operatorname{End}(G)$ and $H$ a characteristic subgroup of $G$. We know $\varphi = \alpha_1 + \cdots + \alpha_n$ for some $\alpha_1,\dots,\alpha_n \in \operatorname{Aut}(G)$. Therefore,
	\[
	\varphi(H) \subseteq \alpha_1(H) + \cdots + \alpha_n(H) \le H,
	\]
and $H$ is fully invariant.
	
(ii) Let $H$ be characteristically inert in $G$ and $\varphi \in \operatorname{End}(G)$. By assumption $\varphi = \alpha_1 + \cdots + \alpha_n$ for some $\alpha_1,\dots,\alpha_n \in \operatorname{Aut}(G)$. Hence, we have
	\[
	\frac{H+\varphi(H)}{H} \;\le\; \frac{H+\alpha_1(H)+\cdots+\alpha_n(H)}{H} \;\cong\; \frac{H+\alpha_1(H)}{H} + \cdots + \frac{H+\alpha_n(H)}{H},
	\]
and each $\dfrac{H+\alpha_i(H)}{H}$ is finite for $i = 1, 2, \dots, n$. This gives that $\dfrac{H+\varphi(H)}{H}$ is finite too.
\end{proof}

There are many important classes of Abelian $p$-groups satisfying the property that the endomorphism ring is additively generated by the automorphism group. For example, if $p\neq 2$, then  torsion-complete $p$-groups and  totally projective $p$-groups even have the stronger property that every endomorphism is a sum of two automorphisms. The issue of the prime not being two is a reflection of a more fundamental property of vector spaces: a vector space $V$  of arbitrary dimension over a field $F$ has this property unless $V$ has dimension one and $F$ is the Galois field of two elements. (For a further discussion see the paper \cite{GPS}.) There is another important result due to Kaplansky which states that a full matrix ring over an arbitrary unital ring has the property that every matrix is the sum of three invertible matrices -- the result appears in \cite{Hen} where it is attributed to Kaplansky. Translating this into endomorphisms and automorphisms we see that every endomorphism of a group of the form $G = X^{(\kappa)}$, where $\kappa$ is an arbitrary cardinal, is a sum of three automorphisms. For our purposes the following weaker result is adequate.

\begin{proposition}\label{square} If $X$ is a group and $G = X \oplus X$, then every endomorphism is a sum of at most four automorphisms.
\end{proposition}

\begin{proof} Every element of the endomorphism ring of $G$ may be represented by a $2 \times 2$ matrix over the ring $R = \End(X)$. Thus, for any such matrix ${\alpha \, \gamma \choose\delta, \beta}$, we have a decomposition
	$${\alpha \, \gamma \choose\delta, \beta} = {\alpha \, 1_X \choose1_X\, 0} + {0 \, -1_X \choose-1_X\, \beta} + {1_X \, \gamma \choose0\, 1_X} + {-1_X \, 0 \choose\delta, -1_X}.$$
Moreover, it is easily seen that each of the matrices in the sum represents an automorphism of $G$
\end{proof}

\subsection{Rank One Torsion-Free Groups}

We start our work here with the following two concrete examples.

\begin{example}\label{Z}
Every subgroup of $\Z$ is simultaneously fully invariant, characteristic, fully inert and characteristically inert; i.e.,
	\[
	\mathcal{F}(\Z) = \mathcal{C}(\Z) = \mathcal{FI}(\Z) = \mathcal{CI}(\Z).
	\]
\end{example}

\begin{proof} We know that $\operatorname{End}(\Z) \cong \Z$ and $\operatorname{Aut}(\Z) = \{\mathrm{id}, -\mathrm{id}\}$, where $\mathrm{id}$ is the identity map (see \cite{F}).
	
So, if $H$ is a subgroup of $\Z$ and $\varphi$ is an endomorphism of $\Z$, then
	$\varphi(x) = nx$ for some $n \in \Z$, and so
	\[
	\varphi(H) = nH \subseteq H.
	\]
This gives that $\dfrac{H + \varphi(H)}{H}$ is trivial, and so $H$ is fully inert. Moreover, because $\operatorname{Aut}(\Z) = \{\mathrm{id}, -\mathrm{id}\}$, every subgroup of $\Z$ is characteristic and characteristically inert, as stated.
\end{proof}

\begin{example}
Every subgroup of $\Q$ is both fully inert and characteristically inert; i.e., $\mathcal{FI}(\Q) = \mathcal{CI}(\Q)$. Moreover, $\mathcal{F}(\Q) = \mathcal{C}(\Q)$.
\end{example}

\begin{proof}
Let $H \le \Q$ and let $\varphi(x) = rx$ ($r \in \Q$) be an arbitrary endomorphism. Then,
	$\varphi(H) = rH$, and if $r = \dfrac{a}{b}$, then $b(rH) = aH \subseteq H$. This gives that
	\[
	\frac{H + \varphi(H)}{H} = \frac{H + rH}{H}
	\]
is finite. Moreover, every endomorphism of $\Q$ is an automorphism, which means
	$\mathcal{F}(\Q) = \mathcal{C}(\Q)$. So, for $\Q$ we have that
	\[
	\mathcal{F}(\Q) = \mathcal{C}(\Q) \subseteq \mathcal{FI}(\Q) = \mathcal{CI}(\Q),
	\]
as required.
\end{proof}

We now have accumulated all the ingredients necessary to prove the following statement.

\begin{theorem}\label{rankonefi}
Let $G$ be a rank one torsion-free group and $H \le G$. Then, the following are true:
	\begin{enumerate}
		\item[(1)] For all $r \in \operatorname{End}(G)$, we have $H \sim rH$.
		\item[(2)] Every subgroup of $G$ is fully inert.
		\item[(3)] Every subgroup of $G$ is characteristically inert.
	\end{enumerate}
This means for a torsion-free rank one group $G$ that $\mathcal{CI}(G) = \mathcal{FI}(G)$.
\end{theorem}

\begin{proof}
(1) Let $r \in \operatorname{End}(G)$ and $r = \dfrac{a}{b}$. Then,
	\[
	b(H + rH) \subseteq bH + aH \subseteq H.
	\]
This shows $\dfrac{H + rH}{H}$ is finite and, therefore,
	$$\left|\dfrac{rH}{H \cap rH}\right| = [rH : H \cap rH]$$ is finite.
	
Moreover, since $\dfrac{a}{b} \in \operatorname{End}(G)$, we have multiplication by $b$ is an automorphism of $G$, because the primes occurring in $b$ have infinite height in $G$. This leads to
	\[
	[H : H \cap rH] = [bH : b(H \cap rH)].
	\]
But, however,
	\[
	\underbrace{b(H \cap rH) = aH \cap bH}_{\textcircled{1}}
	\quad\text{and}\quad
	\underbrace{[bH : aH \cap bH] < \infty}_{\textcircled{2}} .
	\]
	
\medskip
	
\noindent\textcircled{1} If $x \in H \cap rH$, then $x \in H$ and $x = \dfrac{a}{b}h$ for some $h \in H$. Therefore, $bx = ah \in aH$ and $bx \in bH$, so $bx \in aH \cap bH$.
	
Conversely, suppose $y \in aH \cap bH$. Thus, $y = ah_1 = bh_2$ for some $h_1, h_2 \in H$. Therefore, $\dfrac{a}{b}h_1 = h_2 \in H \cap rH$, so $y = bh_2 \in b(H \cap rH)$.
	
\medskip
	
\noindent\textcircled{2} Consider
	\[
	\varphi : bH \longrightarrow \frac{H}{aH},
	\]
which acts by
	$$
	x \longmapsto x + aH.
	$$
Then, $\ker(\varphi) = aH \cap bH$, which suggests
	\[
	\frac{bH}{aH \cap bH} \hookrightarrow \frac{H}{aH}.
	\]
That gives
	\[
	[bH : aH \cap bH] \le [H : aH] < \infty .
	\]
So, with
	\[
	[H : H \cap rH] = [bH : b(H \cap rH)] = [bH : aH \cap bH] < \infty
	\]
at hand, we complete the proof of the relation $H \sim rH$ for all $r \in \operatorname{End}(G)$.
	
\medskip
	
\noindent (2) Because every subgroup $H$ is commensurable with $rH$ for all
	$r \in \operatorname{End}(G)$, we see that $H$ is fully inert in $G$.
	
\medskip
	
\noindent (3) Put
	$P_{\infty}(G) := \{\, p : h_p(G) = \infty \,\}$. Then, one knows with the aid of \cite{F} that
	\[
	\operatorname{Aut}(G) = \Bigl\{ \pm \prod_{p \in P_{\infty}(G)} p^{n_p} \;:\; n_p \in \Z,\ \text{finitely many } n_p \neq 0 \Bigr\}.
	\]
	
Now, if $p \in P_{\infty}(G)$, then $$p^{n}H \subseteq H, ~ p^{-n}H = \dfrac{1}{p^{n}}H.$$ This supplies that $\dfrac{H + p^{n}H}{H}$ is finite. Moreover,
	\[
	\frac{H + p^{-n}H}{H} = \frac{H + \frac{1}{p^{n}}H}{H}
	\]
is finite too. But, because for all $h, h'\in H$, $$p^{n}\!\left(h + \dfrac{1}{p^{n}}h'\right) = p^{n}h + h' \in H$$ holds, it must be that $\mathcal{FI}(G) = \mathcal{CI}(G)$, as pursued.
\end{proof}

\bigskip

To illustrate all of the given above as a concrete example, if $G$ is a rank-one torsion-free group with typeset $(1, 1, 1, \dots)$, we know that $\operatorname{End}(G) \cong \mathbb{Z}$ and that $\operatorname{Aut}(G) = \{\pm 1\}$.
So, same as $G = \mathbb{Z}$, for such a group $G$ we may write $$\mathcal{F}(G) = \mathcal{C}(G) = \mathcal{FI}(G) = \mathcal{CI}(G).$$

\section{Minimal Full and Characteristic Inertia}\label{minfcert}

A central question in the early developments of inertia relates to the converse of Proposition \ref{prop.4} that asks for which groups $G$ it is true that every fully inert subgroup is commensurable with a fully invariant subgroup of $G$?

\medskip

The result is true for direct sums of cyclic groups \cite{GSZ}, torsion-complete groups \cite{GS1} and totally projective groups \cite{Ke}. Our focus in this introductory paper shall be on the first of these classes.

\begin{definition}
A group $G$ is said to have \textit{minimal full inertia} if every fully inert subgroup of $G$ is commensurable with a fully invariant subgroup of $G$. Moreover, $G$ is said to have \textit{minimal characteristic inertia} if every characteristically inert subgroup of $G$ is commensurable with a characteristic subgroup of $G$.
\end{definition}

We now have some simple results connecting the concepts of minimal full and characteristic inertia.

\begin{proposition}\label{prop.5}
If $\mathcal{C}(G) = \mathcal{F}(G)$ and $G$ has minimal characteristic inertia, then $G$ has minimal full inertia.
\end{proposition}

\begin{proof}
If $H \in \mathcal{FI}(G)$, then $H\in \mathcal{CI}(G)$ and so, since $G$ is assumed to have minimal characteristic inertia, $H\sim C$ for some characteristic subgroup $C$ of $G$. By hypothesis, we then deduce $C \in \mathcal{F}(G)$, whence $H\sim C$, a fully invariant subgroup of $G$. However, as $H$ was arbitrary in $\mathcal{FI}(G)$, $G$ has minimal full inertia, as claimed.
\end{proof}

\begin{proposition}\label{prop.6}
If $\mathcal{CI}(G) = \mathcal{FI}(G)$ and $G$ has minimal full inertia, then $G$ also has minimal characteristic inertia.
\end{proposition}

\begin{proof}
Let $H \in \mathcal{CI}(G)$, then by hypothesis $H \in \mathcal{FI}(G)$, and because $G$ has minimal full inertia, we obtain $H \sim C$ for some $C \in \mathcal{F}(G)$. But, $\mathcal{F}(G) \subseteq \mathcal{C}(G)$, and so $H \sim C$ for some characteristic subgroup $C$ of $G$, as asserted.
\end{proof}

Our aim in this section is to present a unified, but also not too complex, approach showing that the classes of direct sums of cyclic $p$-groups and free groups have minimal full inertia (for the minimal characteristic inertia of $p$-torsion direct sum of cyclic groups, we refer the interested readers to \cite{D}). Contrastingly, the proofs for torsion-complete $p$-groups and totally projective $p$-groups are considerably more technical and even the original proof for the class of direct sums of cyclic $p$-groups is quite complicated. The key unifying result is based on the work \cite{CDG} by Chekhlov and the first two authors (compare also with \cite{C}).

Suppose then that $G = \bigoplus\limits_{i \in I} G_i$, $H$ is fully inert in $G$ and $\pi_i \ (i \in I)$ denote the canonical projections of $G$ onto $G_i$. From our earlier discussions in the preceding sections, we know that each quotient of the form $\pi_i(H)/(H \cap \pi_i(H))$ is finite, and so it is easy to see that $H \cap \pi_i(H) = H \cap G_i$. Thus, for each $i \in I$, the quotient $\pi_i(H)/(H \cap G_i)$ is finite as well.

\medskip

Our next lemma is simple but key (see \cite{C}).

\begin{lemma}\label{key} Let $G = \bigoplus\limits_{i \in I}G_i$, where $I$ is an infinite indexing set, and let $H$ be a fully inert subgroup of $G$. If the quotient $(\bigoplus\limits_{i \in I} \pi_i(H))/H$ is infinite, then there is an infinite subset $J$ of $I$ such that $\pi_j(H) \neq H \cap G_j$ for all $j \in J$.
\end{lemma}

\begin{proof} Note that $\bigoplus\limits_{i \in I}(H \cap G_i) \leq H$ and so the quotient $(\bigoplus\limits_{i \in I}\pi_i(H))/H$ is a homomorphic image of $$(\bigoplus\limits_{i \in I}\pi_i(H))/(\bigoplus\limits_{i \in I} (H \cap G_i)) \cong \bigoplus\limits_{i \in I}(\pi_i(H)/H \cap G_i)  \quad (1).$$ If the inequality $\pi_j(H) \neq H \cap G_j$ holds for only a finite collection of indices $j \in J \subseteq I$, then the RHS of (1) reduces to a direct sum of finitely many terms $\bigoplus\limits_{j \in J}(\pi_j(H)/(H \cap G_j))$ and, as observed above, each of these terms is finite. Therefore, the quotient $\bigoplus\limits_{i \in I}\pi_i(H))/H$ is finite -- contradiction. So, we conclude that $\pi_j(H) \neq H \cap G_j$ holds for infinitely many indices $j \in J \subseteq I$, as needed.
\end{proof}

Returning to the situation when $G = \bigoplus\limits_{i \in I}G_i$ and $H$ is fully inert in $G$, consider now the quotient $\bigoplus\limits_{i \in I}(H)$, where the $\pi_i$ are the associated canonical projections of $G$ onto $G_i$.

If this quotient is infinite, then we know from Lemma \ref{key} that there is an infinite subset $J$ of $I$ such that $\pi_j(H) \neq H \cap G_i$. Choose $a_1 \in \pi_{i_1}(H) \setminus H$; this is possible for any $i_1 \in J$. Now, construct inductively a sequence of elements $a_n \ (n < \omega)$ as follows: If distinct indices $i_1, i_2, \dots , i_n \in J$ and elements $a_1, a_2 \dots , a_n$ are already chosen with $a_j + H \notin \langle a_1 + H, a_2 + H, \dots , a_{j-1}\rangle$, then, as $H$ is fully inert in $G$, the factor group $$(\sum\limits_{j = i_1, \dots, i_n}\pi_j(H) + H)/H$$ is finite, and so we may find an index $i_{n_1} \in J$ such that $a_{n+1} \in \pi_{i_{n+1}}(H)$ and $$a_
{n+1} + H \not\in \langle a_1 + H, \dots , a_n +H\rangle.$$

Next, if $T \langle a_n \mid n = 1, 2, \dots \rangle$, then the quotient group $(T+H)/H$ is infinite while  $\psi = \sum\limits_n \pi_n$ is an endomorphism of $G$ with $\psi(T) \leq \psi(H)$. This leads to the contradiction that $$\mid (\psi(H) +H)/H \mid \geq \mid (T + H)/H \mid \geq \aleph_0.$$
Thereby, we have established the following assertion.

\begin{proposition}\label{key2} Let $G = \bigoplus\limits_{i \in I}G_i$ with canonical projections $\pi_i:G \to G_i$. If $H$ is fully inert in $G$, then $H$ is of finite index in $\bigoplus\limits_{i \in I} \pi_i(H)$.
\end{proposition}

We can actually say a good deal more about the situation in the above Proposition \ref{key2}. We already know from our previous discussions that each $\pi_i(H)$ is fully inert in $G_i$, but, in fact, almost all of the $\pi_i(H)$ are fully invariant in the $G_i$.

To see this, assume the contrapositive claim that there is an infinite subset $S$ of $I$ such that $\pi_s(H)$ is not fully invariant in $G_s$ for each $s \in S$. Then, there exist endomorphisms $f_s \in \End(G_s) \ (s \in S)$ such that $f_s(\pi_s(H)) \nleq \pi_s(H)$. Choose, for each $s \in S$, an element $x_s \in H$ such that $f_s(\pi_s(x_s)) \not\in \pi_s(H)$. Now, $f_s(\pi_s(x_s)) \in G_s$, so $$\pi_s(f_s\pi_s(x_s)) = f_s\pi_s(x_s) \not\in \pi_s(H),$$ whence $f_s\pi_s(x_s) \not\in H$. Further, consider the set of elements $$\{ f_s\pi_s(x_s) + H: s \in S\}$$ of the quotient $(f_s\pi_s(H) + H)/H$. Observe that the elements listed are distinct: In fact, if $f_s\pi_s(x_s) + H = f_t\pi_t(x_t) + H$ for $s \neq t \in S$, then $f_s\pi_s(x_s) - f_t\pi_t(x_t) \in H$ and next, applying the map $\pi_s$, we obtain the contradiction $\pi_sf_s\pi_s(x_s) = f_s\pi_s(x_s) \in \pi_s(H)$. Hence, there are at most a finite number of indices $i \in I$ for which $\pi_i(H)$ is not fully invariant in $G_i$. Removing the groups $G_i$ corresponding to this finite set, we arrive at an infinite subset $I_0$ of $I$ with $I \setminus I_0$ finite such that $\pi_i(H)$ is fully invariant in $G_i$ for all $i \in I_0$.

\medskip

Our final observation in this situation is that with a little further refinement we can deduce a very strong result saying that {\it there is a finite subset $I^*$ of $I$ with the property that $\bigoplus\limits_{i \in I\setminus I^*}\pi(H)$ is fully invariant in $\bigoplus\limits_{i \in I\setminus I^*} G_i$}. The key point here is that many \lq\lq off diagonal\rq\rq \ mappings from $G_i \to G_j \ (i \neq j)$ have the property that they map the subgroups $H_i \to H_j$.

Before proceeding to the details of this proof let us make a simplification in notation by writing $H_i = \pi_i(H)$, and also note that we may assume that $H_i$ is fully invariant in $G_i$ for all $i \in I$. Consider now the set $$\mathcal{S} := \{(i, j) \in I \times I ~ | ~ {\rm there \ is} \ \f_{ij}: G_j \to G_i \ {\rm with} \ \f_{ij}(H_j) \nsubseteq H_i \}.$$ If the set $\mathcal{S}$ contains infinitely many distinct first co-ordinates $i$, then we can define a map $\psi:G \to G$ as follows: Set $\psi (G_j) = \f_{ij}(G_j)$ for each of the suitable $i$ and extend trivially on the remaining summands of $G$.

Furthermore, by our definition of $\mathcal{S}$, we know that there is an element, $x_i \in G_i$ say, with $x_i \in \f_{ij}(H_j) \setminus H_i$. Consider the quotient $(\psi(H) + H)/H$; it contains the co-sets $x_i + H$ which are all distinct, since if $x_i + H = x_t + H$ for some $t \neq i$, we have $x_i - x_t \in H$ and next applying the map $\pi_i$ we get that $$x_i = \pi_i(x_i - x_t) \in \pi_i(H) = H_i.$$ Thus, the quotient $(\psi(H) + H)/H$ is infinite, contrary to $H$ being fully inert in $G$. Hence, $\mathcal{S}$ has finitely many first co-ordinates $i$ and, if we delete this finite set from $I$, we can get a further infinite co-finite subset, say $I_1$ of $I$, where, for all $\f \in \Hom(G_j, G_i)$, the containment $\f(H_j) \leq H_i$ is fulfilled.

Now, working with the subset $I_1$ and reversing the roles of $i$ and $j$ in the previous argument, this will again gives us a finite number of indices $j$ to discard, and therefore the resulting infinite co-finite subset of $I_2$ will have the property that all \lq off-diagonal\rq \ homomorphisms $\alpha \in \Hom(G_i, G_j) \ (i \neq j \in I_2)$ have the property that $\alpha(H_i) \leq H_j$. Set $I := I^* \cup I_2$. Then, the subgroups $H_i \ (i \in I\setminus I^*)$ are also fully invariant in the corresponding groups $G_i$, and it follows from Proposition \ref{offdiag} below that $\bigoplus\limits_{i \in I\setminus I^*}\pi_i(H)$ is fully invariant in $\bigoplus\limits_{i \in I\setminus I^*}G_i$, as we asked for.

\begin{proposition}\label{offdiag} If $G = \bigoplus\limits_{i \in I} G_i$ and $H = \bigoplus\limits_{i \in I} H_i$, where $H_i \leq G_i$, and if $H_i$ is fully invariant in $G_i$ such that every homomorphism $\phi_{ij}:G_i \to G_j \ (i,j \in I)$ maps $H_i$ into $H_j$, then $H$ is fully invariant in $G$.
\end{proposition}

\begin{proof}
Fix an index $i_0 \in I$ and consider a map $\phi: G_{i_0} \to G$. Let $x \in H_{i_0} \leq G_{i_0}$. Then, $\phi(x) = g_{k_1} + g_{k_2} + \dots  + g_{k_n}$ for some finite set $k_1, k_2, \dots , k_n \subseteq I$ and $g_{k_j} \in G_{k_j}$. But, for each $(k_1 \leq k_j \leq k_n)$, $\pi_{k_j}\phi$ is a mapping from $G_{i_0} \to G_{k_j}$ and so $\pi_{k_j}\phi(x) = g_{k_j} \in H_{k_j}$. Hence, $\phi(h') \in H$. Moreover, for an arbitrary element $h \in H$, we observe that $h$ is a finite sum of elements of the form $x_{j_0} + \dots + x_{j_n}$, so that $\phi(h) = \phi(x_{j_0}) + \dots + \phi(x_{j_n}) \in H$. Finally, $H$ is fully invariant in $G$.
\end{proof}	

Summarizing the discussion presented above, we have derived the following pivotal tool.

\begin{proposition}\label{ChekSal} Let $H$ be a fully inert subgroup of the group $A = \bigoplus\limits_{i \in I}G_i$, where the index set $I$ is infinite, and let $\pi_i$ denote the canonical projections from $G$ onto $G_i$. Then, $H$ is commensurable with $\bigoplus\limits_{i \in I}\pi_i(H)$, the subgroups $\pi_i(H)$ are fully inert in $G_i$ and almost all $\pi_i(H)$ are fully invariant in $G_i$. Furthermore, there is a finite subset $S \subseteq I$ such that $\bigoplus\limits_{i \in I\setminus S}\pi_i(H)$ is fully invariant in $\bigoplus\limits_{i \in I\setminus S}G_i$. \end{proposition}

We are now in a position to show that direct sums of cyclic $p$-groups have minimal full inertia. To that target, let us write $G = \bigoplus\limits_{i \in I} G_i$, where each $G_i$ is cyclic of order $p^{n_i}$ for some integer $n_i \geq 1$. Now, if $H$ is an arbitrary fully inert subgroup of $G$, we know from Proposition \ref{ChekSal} that:

\medskip

$\bullet$ $H$ is commensurable with $\bigoplus\limits_{i \in I} \pi_i(H)$.

\medskip

$\bullet$ There is a finite subset, say $S$ of $I$, such that $\bigoplus\limits_{i \in I \setminus S}\pi_i(H)$ is fully invariant in $\bigoplus\limits_{i \in I \setminus S}G_i$.     		 	

\medskip

So, one writes that $G = A \oplus B$, where $B = \bigoplus\limits_{i \in S} G_i$ and $A = \bigoplus\limits_{i \in I \setminus S} G_i$. Since $S$ is finite and each $G_i \ (i \in S)$ is finite, we see that $B$ is a finite group; let $$K := \bigoplus\limits_{i \in I \setminus S}\pi_i(H), \ L := \bigoplus\limits_{i \in S} \pi_i(H),$$ so that $K$ is fully invariant in $A$. Now, consulting with Lemma \ref{gsz15}, there is a subgroup $C$ of $B$ such that $M = K \oplus C$ is fully invariant in $G$. As $B$ is finite, so too is $C$ and hence $K \sim K \oplus C = M$ as the latter is fully invariant in $G$. However, $B$ being finite enables us that $L$ is finite too, and so $H \sim K \oplus L \sim K \sim M$, so that $H$ is commensurable with a fully invariant subgroup of $G$. Since $H$ was an arbitrary fully inert subgroup of $G$, we have established the following.

\begin{theorem}\label{dspcyclicsmin} Any direct sum of cyclic $p$-groups has minimal full inertia.
\end{theorem} 		 	

Our next objective is to apply similar arguments to show that a free group of arbitrary rank also has minimal full inertia. First, we need some preliminary results beginning with the following one.

\begin{lemma}\label{finrankmin} Suppose that $L$ is fully inert in the free group $B$ of finite rank. Then, $B/L$ is finite.
\end{lemma}

\begin{proof} Put $B := \bigoplus\limits^{k}_{i = 1} \langle e_i\rangle$, where each $\langle e_i\rangle \cong \Z$. Now, one inspects that $L \cap \langle e_i\rangle$ has the form $\langle n_ie_i\rangle$, where $n_i$ is finite. Hence, $B/L$ is torsion, and so finite, as required, unless $L \cap \langle e_j\rangle = 0$ for some $1 \leq j \leq k$. We claim that this latter cannot occur.  		 	
	
To sustain this, suppose that there is such an index $j$ with $L \cap \langle e_j\rangle = 0$. Choose an element $0 \neq y \in L$; since $y$ is necessarily of the form $y = \sum c_ie_i$, there must be an integer, $c_t$ say, that is not zero. Define the mapping $\psi: B \to B$ by linear extension of the rule $e_t \mapsto e_j, \ e_i \mapsto 0$ for $i \neq t$. So, $\psi(y) = c_te_j$ and thus $ 0 \neq c_te_j + L \in (\psi(L) +L)/L$; as $L$ is fully inert in $B$, the last quotient has finite order and so $nc_te_j \in L$ for some finite $n \neq 0$ contradicting $L \cap \langle e_j\rangle = 0$, as expected.
\end{proof}

As a useful consequence, we yield:

\begin{corollary}\label{corfinert} If $L, M$ are fully inert subgroups of the free group $B$ and $B$ has finite rank, then $L, M$ are commensurable. In particular, if $L, M$ are fully invariant in $B$, then $L \sim  M$.
\end{corollary}

\begin{proof} Exploiting Lemma \ref{finrankmin}, the quotients $B/L$ and $B/M$ are both finite so that $L \sim B$ and also $M \sim B$. It follows from the symmetric and transitive properties of commensurability that $L \sim M$. The final conclusion follows from the observation that, if $L, M$ are fully invariant in $B$, then they are certainly fully inert in $B$.
\end{proof}

Note that an immediate consequence of the above is that a finite rank free group $B$ has minimal full inertia: Indeed, if $L$ is fully inert in $B$, then $L$ is commensurable with the fully invariant \lq subgroup\rq \ $B$ itself.

\medskip

Now, let $G = \bigoplus\limits_{i \in I} G_i$, where each $G_i$ is isomorphic to $\Z$, and $I$ is an infinite indexing set. Proceeding exactly as in the case of direct sums of cyclic $p$-groups, if $H$ is fully inert in $G$, then we have that:

\medskip

$\bullet$ $H$ is commensurable with $\bigoplus\limits_{i \in I} \pi_i(H)$.

\medskip

$\bullet$ There is a finite subset, say $S$ of $I$, such that $\bigoplus\limits_{i \in I \setminus S}\pi_i(H)$ is fully invariant in $\bigoplus\limits_{i \in I \setminus S} G_i$.     		 	

\medskip

Write $G = A \oplus B$, where $A := \bigoplus\limits_{i \in I \setminus S} G_i, B := \bigoplus\limits_{i \in S} G_i$; note that $B$ is then free of finite rank. We also have $H \sim K \oplus L$, where $K = \bigoplus\limits_{i \in I \setminus S}\pi_i(H)$ and $L = \bigoplus\limits_{i \in S}\pi_i(H)$; notice then that $K$ is a fully invariant subgroup of $A$. Since $H$ is fully inert in $A \oplus B$ by hypothesis, it follows from Proposition \ref{offdiag} that
$K \oplus L$ is fully inert in $A \oplus B$. This now insures that $L$ is fully inert in $B$: Indeed, if $\phi$ is an arbitrary endomorphism of $B$, let $\psi = 0 \oplus \phi$. Therefore, from the fact that [$(L \oplus K) + \psi(L \oplus K)]/(L \oplus K)$ is finite, it follows that $(L + \phi(L))/L$ is finite too.

Now, we invoke Lemma \ref{gsz15} again to obtain a fully invariant subgroup $C$ of $B$ such that $K \oplus C$ is fully invariant in $G$; note that the construction of $C$ in Lemma \ref{gsz15} ensures $C \neq \{0\}$\}, since $\Hom(A, B)  \neq 0$. Since $C$ is fully invariant in $B$, it follows from Corollary \ref{corfinert} that $B/C$ is finite and so $C \sim B$, which in turn forces that $(C \cap L) \sim L$.

Moreover, $$C/(C \cap l) \cong (C + L)/L \leq B/L,$$ as the last term here is finite combining Lemma \ref{finrankmin} and the fact that $L$ is fully inert in $B$. Thus, $$C \sim (C \cap L) \sim L$$ and from this it follows that $$H \sim (K \oplus l) \sim (K \oplus C);$$ notice that the final term is fully invariant in $G$ and so we have established the following.

\begin{theorem}\label{freemin} If $G$ is a free group of arbitrary rank and $H$ is a fully inert subgroup of $G$, then $H$ is commensurable with a fully invariant subgroup of $G$. Equivalently, free groups have minimal full inertia.
\end{theorem}

\begin{proof} If $G$ has finite rank, then $G/H$ is finite and so $H \sim G$ itself. If $I$ is infinite, then the argument above confirms the result.
\end{proof}

An immediate question arises: what can we say about the class of direct sums of cyclic $p$-groups and the class of free groups in terms of minimal characteristic inertia?

Consider firstly the situation where $G$ is a free group. If $G$ has infinite rank then it can be represented as $G = X \oplus X$, where $X \cong G$. It follows from Proposition \ref{square} that $\Aut(G)$ generates $\End(G)$ and an appeal to Proposition \ref{prop.1} yields the result that $\mathcal{CI}(G) = \mathcal{FI}(G)$. It then follows from Proposition \ref{prop.6} that $G$ has minimal characteristic inertia. In the finite rank case the endomorphism ring of $G$ is the full $n \times n$ matrix ring over $\Z$, where $n = r(G)$ and then every endomorphism is, by Kaplansky's result, a sum of (three) automorphisms and the result follows as before. We remark that a direct proof of the finite rank case can be obtained using a matrix argument invoking the so-called {\it Smith Normal Form} which is well-known in the linear algebra.

However, the situation for direct sums of cyclic $p$-groups is more complicated due mainly to the fact that the prime $p = 2$ behaves badly. When $p \neq 2$ it is true, but a little more complicated to show that every endomorphism is a sum of a finite number of automorphisms. Assuming this, then a similar argument to that used above for free groups shows that direct sums of cyclic $p$-groups has minimal characteristic inertia provided that $p \neq 2$. The situation when $p = 2$ is significantly different; for example, if $B = \bigoplus_{n = 1}^{\infty} B _n$, where each $B_n$ is a single copy of $\Z(p^n)$, then the subring generated by the automorphisms of $B$ is properly contained in the endomorphism ring $\End(B)$. This result is a special case of a theorem of Pierce appearing as Theorem 14.9 in \cite{Pi}. Many other interesting facts about minimal characteristic inertia may be found in \cite{DK}.

\medskip

As mentioned earlier, minimal full inertia holds for the classes of torsion-complete $p$-groups and also for totally projective $p$-groups. So, in some sense, minimal full inertia seems to be a property of \lq well-behaved \rq \ classes of groups. To date we have not provided examples of groups which do not have minimal full inertia. Our next examples rectify this omission, but inevitably they require some technical arguments. Nevertheless, our first example is reasonably straightforward (see \cite{Ch}). Recall that in Theorem \ref{rankonefi} above, we showed that all subgroups of a rank one group $R$ are fully inert in $R$, a fact that we will use in what follows.

\begin{example}\label{rankonenmim} The following conditions are equivalent for a rank one group $R$:
	
(a) Every subgroup of $R$ is commensurable with some fully invariant subgroup of $R$;
	
(b) Every subgroup of $R$ is fully invariant;
	
(c) $R\neq pR$ for every prime $p$.
\end{example}

\begin{proof} Assuming we have established that the above statements are equivalent, it is easy to find a rank one group which does not have minimal full inertia: In fact, simply choose a rank one group $G$ such that $G = pG$ for some prime $p$.
	
\medskip
	
To establish the equivalence we proceed as follows:
	
\medskip
	
(a) $\Rightarrow$ (c): If (a) holds but (c) fails, then there is a prime $p$ for which $R = pR$. The cyclic subgroup $\Z \leq R$ is fully inert in $R$ since, as we observed in Theorem \ref{rankonefi} and noticed above, every subgroup of a torsion-free group of rank one is fully inert. So, $\Z \sim F$ for some fully invariant subgroup $F$ of $R$. But, if $R = pR$, then $F = pF$: In fact, clearly, $pF \leq F$ but the condition that $R = pR$ implies that the mapping $\phi:R \to R$ given by $\phi(r) \mapsto \frac{1}{p}r$ is well-defined and the full invariance of $F$ means $\phi(F) \leq F$, i.e., $F \leq pF$. This now yields that $F/(F \cap \Z)$ is both finite and $p$-divisible, which is however impossible. Hence, $R \neq pR$ for any prime $p$.
	
(c) $\Rightarrow$ (b): If $R \neq pR$ for any prime $p$, then a simple check verifies that the reduced type of $R$ is $(0, 0, \dots , 0, \dots)$, and so the endomorphism ring of $R$ is isomorphic to the ring $\Z$. Consequently, every subgroup of $R$ is fully invariant in $R$ and, in particular, every fully inert subgroup of $R$ is fully invariant in $R$.
	
That (b) $\Rightarrow$ (a) is immediate, completing all details.
\end{proof}

Our next example shows that $p$-groups in general may fail to have minimal full inertia. The proofs of both parts of the example require some technical considerations which would take us too far afield; detailed proofs can be found in \cite{GS2}.

\begin{example}\label{noclosed} (i) Let $G=B_1\oplus \bar B_2$, where $B_1$ is the standard unbounded direct sum of cyclic $p$-groups $\bigoplus\limits_{n = 1}^{\infty} \Z(p^n)$, and $\bar B_2$ is torsion-completion of $B_1$. Then, $G$ does not have minimal full inertia.
	
(ii) Let $G$ be the so-called Pierce group with $B \leq G \leq \bar{B}$ such that $\End (G) = J_p \oplus E_s(G)$, where $J_p$ denotes the ring of $p$-adic integers, and $E_s(G)$ is the ideal of small endomorphisms of $G$. Then, $G$ does not have minimal full inertia.
\end{example}

Note that part (i) of Example \ref{noclosed} also illustrates that the property of having minimal full inertia is {\it not} closed under direct sums: indeed, the groups $B_1$ and $B_2$ both have minimal full inertia, but their direct sum $G$ does {\it not}.

\section{Uniform Concepts}\label{unicon}

In this section, we wish to consider situations that strengthen the notions of full invariance and full inertia; we shall also consider the corresponding characteristic notions. In keeping with our approach in this paper, we concentrate initially on the simpler uniform fully invariant and characteristic properties.

\begin{definition}\label{uni} We say that a subgroup $U$ of a group $G$ is {\it uniformly fully invariant}, provided that $U$ is fully invariant in $G$ and there is a positive integer $k$ such that the cardinality of $U/\phi(U)$ is bounded by $k$ for all non-trivial endomorphisms $\phi$ of $G$. By analogy, we say that a subgroup $V$ of a group $G$ is {\it uniformly characteristic}, provided that $V$ is characteristic in $G$ and there is a positive integer $l$ such that the cardinality of $U/\psi(U)$ is bounded by $l$ for all non-trivial automorphisms $\psi$ of $G$.
\end{definition}

We can characterize uniformly fully invariant subgroups in all generality. To that end, we need some preliminary technicalities, the first of which is well-known whose proof follows at once from Proposition~\ref{dirsum} and so is formulated only for sake of completeness.

\begin{proposition}\label{1old}
If $G=A\oplus B$ and $H$ is fully invariant in $G$, and if $\pi , \rho$ are the corresponding canonical projections of $G$ onto $A,B$, then $$H= (H\cap A )\oplus (H\cap B), ~ \pi (H)=H\cap A, ~ \rho (H)= H\cap B.$$
\end{proposition}

\begin{proposition}\label{t.f}
If $H$ is a uniformly fully invariant subgroup of a torsion-free group $G$, then $G=H\cong \mathbb{Q}$.
\end{proposition}

\begin{proof} First, we shall prove that $H$ is a divisible subgroup of $G$ in a way of contradiction. So, let $H$ be non $p$-divisible for a prime $p$. Thus, $H\neq pH$ giving that $|H/pH|> 1$, and using the torsion freeness of $H$, the chain
	$
	H> pH> p^2 H>\cdots
	$
of subgroups will be strictly descending. Moreover, torsion freeness implies that
	$$
	\frac{H}{pH}\cong \frac{pH}{p^2 H} \cong \cdots \cong \frac{p^k H}{p^{k+1} H} \cong \cdots ,
	$$
and the sequence
	$$
	0\longrightarrow \frac{pH}{p^2 H}\longrightarrow \frac{H}{p^2 H} \longrightarrow \frac{H}{pH} \longrightarrow 0
	$$
is exact, which yields $$|H/p^2 H| = |H/pH|^2.$$
	
Arguing in similar manner, one discovers that $$|H/p^k H| = |H/pH|^k$$ for all $k$, that means the sequence
	$$
	|\frac{H}{pH} |< |\frac{H}{p^2 H} | < \cdots
	$$
is simultaneously strictly increasing and unbounded. Hence, for some integer $n$, it must be that $| H/p^n H |> l$ for some integer $l>1$.
	
Now, considering the endomorphism $\varphi_{p^n}$ of $G$ given by multiplication by $p^n$, we obtain
	$$
	| \frac{H}{\varphi_{p^n} (H)} | = | \frac{H}{p^n H} |> l,
	$$
which is a contradiction. Therefore, $H$ is necessarily divisible whence it is a direct summand of $G$.
	
Furthermore, we can write $G= H \oplus A$ for some non-zero subgroup $A$ of $G$, and consider the endomorphism
	$$
	\pi_A : H \oplus A \longrightarrow H \oplus A$$ defined by
	$$
	(h, a )\longmapsto (0, a).
	$$
Consequently, one verifies that $\pi_A (H)=0$ and $$| H/ \pi_A (H) | = | H |,$$ which cardinality is obviously unbounded. This contradiction manifestly shows that $G=H$.
	
However, since $H$ is torsion-free and divisible, we establish $H\cong \oplus_n \mathbb{Q}$ for some $n\geq 1$. But, by an argument analogous to that given above, it can be shown that if the rank of $H$ is greater than one, then this subgroup will no longer be uniformly fully invariant in $G$. Finally, $G=H\cong \mathbb{Q}$, as claimed.
\end{proof}

We now proceed by proving the following assertion.

\begin{proposition}\label{2}
If $H$ is a uniformly fully invariant subgroup in a group $G$ and $G$ has a non-trivial finite direct summand, then $H$ is finite.
\end{proposition}

\begin{proof}
Write $G=A\oplus G'$ for some non-trivial finite group $A$. If we assume the contrary that $H$ is not finite, and that $\pi$ is the canonical projection of $G$ onto $A$, then $\pi$ is a non-trivial endomorphism of $G.$
	
Since $H$ is uniformly fully invariant in $G$, it is fully invariant in $G$ and, with Proposition~\ref{1old} at hand, $$\pi (H)=H\cap A \leq A$$ is finite. But, then $$| H/ \pi (H) | = | H|$$ has to be infinite, contrary to assumption on $H$ to be uniformly fully invariant in $G$. So, $H$ is indeed finite, as asserted.
\end{proof}

As an immediate consequence, we extract:

\begin{corollary}
If $G$ is a reduced group that is either torsion or mixed, then $H$ being uniformly fully invariant in $G$ forces $H$ to be finite.
\end{corollary}

We also state the following useful assertion.

\begin{proposition}\label{3old}
If $H$ is a uniformly fully invariant subgroup in a group $G$ and $G$ has a direct summand isomorphic to $\mathbb{Z}(p^\infty )$ for some prime $p$, then either $H=G\cong \mathbb{Z}(p^\infty)$ or $H$ is finite.
\end{proposition} 	

\begin{proof}
Write $G= A \oplus G'$, where $A \cong \mathbb{Z}(p^\infty)$ for some prime $p$. If, for a moment, $G' = \{ 0 \}$, then $G=A$ and so $H$ is either a finite cyclic group or $H= A= G$.
	
Thereby, we may assume that $G' \neq \{ 0 \}$. Suppose now that $H$ is infinite. Since $H$ is fully invariant by hypothesis, and if $\rho$ is the canonical projection $\rho : G \longrightarrow G'$, then $\rho$ is a non-trivial endomorphism of $G$ such that $\rho (H)=H\cap G'$.
Hence, one routinely inspects that
	$$
	| \frac{H}{\rho (H)} | =| \frac{(H \cap A ) \oplus (H\cap G' )}{(H\cap G' )} | = | H\cap A | .
	$$
	If $| H\cap A |$ is infinite, this would contradict $H$ being uniformly fully invariant in $G$. Thus, we may assume that $| H\cap A |$ is finite.
	
However, if $\pi : G \longrightarrow A$ is the canonical projection, we have $\pi (H)=H\cap A$ finite. Therefore, it follows that
	$$
	| \frac{H}{\pi (H)} | = | \frac{H}{H\cap A} | = | H | \geq \aleph_0 ,
	$$
again deriving a contradiction. So, we finally deduce that $H$ is finite, as required.
\end{proof}

\begin{proposition}\label{4}
If $H$ is a uniformly fully invariant subgroup in a group $G$ and $G$ has a direct summand $A \cong \mathbb{Q}$, then either $H =G \cong \mathbb{Q}$ or $H$ is finite.
\end{proposition} 	

\begin{proof}
Write $G= A\oplus G'$. If $G'=\{ 0 \}$, then $G=A$ is torsion-free and, with the aid of Proposition~\ref{t.f}, $H=G \cong \mathbb{Q}$. So, we can assume $G' \neq \{ 0 \}$. Again, let $\rho : G \longrightarrow G'$ be the canonical projection. Thanks to the fully invariance of $H$ in $G$, we arrive at $$H= ( H \cap A ) \oplus (H \cap G' )$$ and $\rho (H) = H \cap G'$. Note that $\rho$ is actually a non-trivial endomorphism of $G$. As in the proof of Proposition~\ref{3old}, one deduces that $$| H/ \rho (H) | = | H\cap A|,$$ and since the latter term cannot have infinite cardinality in virtue of uniform full invariance of $H$ in $G$, the torsion- freeness of $A$ ensures at once that $H \cap A = \{ 0 \}$.
	
Moreover, if $\pi$ is the canonical projection of $G$ onto $A$, we come to $$\pi (H) = H \cap A = \{ 0 \},$$ and hence $$| H/ \pi (H) | = | H |$$ guaranteeing that $H$ must be finite, as requested.
\end{proof}

Summarizing the results established above, we record the desired classification.

\begin{theorem}
Suppose $H$ is a uniformly fully invariant subgroup of a group $G$. The following are true:
	\item[(1)] If $G$ is torsion-free, then $H=G \cong \mathbb{Q}$.
	\item[(2)] If $G$ has a direct summand isomorphic to $\mathbb{Q}$, then either $H=G \cong \mathbb{Q}$
or $H$ is finite.
	\item[(3)] If $G$ has a direct summand isomorphic to $\mathbb{Z}(p^ \infty)$ for some prime $p$,
then either $H= G \cong \mathbb{Z}(p^ \infty)$ or $H$ is finite.
	\item[(4)] If $G$ is reduced which is either torsion or mixed, then $H$ is finite.
\end{theorem}

\medskip

We move now to consider notions which generalize those given in Definition~\ref{uni}, namely the notions of {\it uniform full inertia} and {\it uniform characteristic inertia}.

\begin{definition}
A subgroup $H$ of a group $G$ is said to be uniformly fully inert if there exists a positive integer $n$ such that $$\mid \phi(H)/(H \cap \phi(H))\mid \leq n$$ for every endomorphism $\phi$ of $G$; analogously, $H$ is said to be uniformly characteristically inert if a similar bound exists for the same quotient about all automorphisms $\psi$ of $G$.
\end{definition}

Our first example shows that the uniform notion is strictly stronger.

\begin{example} There exists a group $G$ having a fully inert (respectively, a characteristically inert) subgroup $H$ which is not uniformly fully inert (respectively, uniformly characteristically inert).
\end{example}

\begin{proof} It just suffices to use the argument given the proof of Proposition \ref{t.f}. 
\end{proof}

We have seen earlier in Proposition \ref{prop.4} that a subgroup commensurable with a fully inert subgroup of a group $G$ is itself fully inert in $G$. We also noted in Subsection~\ref{CIS} that the corresponding result is true for subgroups commensurable with a characteristically inert subgroup.

\medskip

Our objective now is to establish a parallel result in the uniform situation. Our proof is based on that of \cite[Proposition 2.1]{DDS}.

\begin{proposition}\label{communif} If $H$ is a uniformly fully inert (respectively, a uniformly characteristically inert) subgroup of the group $G$ and $K$ is a subgroup of $G$ commensurable with $H$, then $K$ is uniformly fully inert (respectively, uniformly characteristically inert) in $G$.
\end{proposition}

\begin{proof}
We shall only present the proof in the uniformly fully inert case; it will be next clear that the uniformly characteristically inert case follows in an identical way.
	
If $H \sim K$, then we know from standard properties of commensurability that $H \sim H \cap K \sim K$, and so it follows that the quotients $H/(H \cap K)$ and $K/(K \cap H)$ are both finite. Moreover, as $H$ is uniformly fully inert in $G$, there is an integer, $N$ say, such that $\mid \phi(H)/(H \cap \phi(H))\mid \leq N$ for all endomorphisms $\phi$ of $G$. It then follows that the product
	$$\mid H/(\phi(H) \cap H)\mid \cdot \mid K/(K \cap H)\mid \cdot \mid \phi(H)/(H \cap \phi(H))\mid$$ is bounded by a finite integer, $L$ say, which does not depend on the endomorphism $\phi$.
	
We now claim that the cardinality $\mid \phi(K)/(\phi(H) \cap H \cap \phi(K) \cap K) \mid $ divides this product $$\mid H/(\phi(H) \cap H)\mid \cdot \mid K/(K \cap H)\mid \cdot \mid \phi(H)/(H \cap \phi(H))\mid.$$
	
In fact, assuming for the moment that we have established the claim, consider the chain $$ \phi(K) \geq (\phi(K)\cap K) \geq \phi(H) \cap H \cap \phi(K) \cap K.$$ Hence, it follows that $\mid \phi(K)/(\phi(K) \cap K)\mid$ divides $\mid \phi(K)/(\phi(H) \cap H \cap \phi(K) \cap K)\mid$ and so the claim shows that $\mid \phi(K)/(\phi(K) \cap K)\mid$ is bounded by the integer $L$ which does not depend on the endomorphism $\phi$, thereby establishing the desired result.
	
The proof of the claim utilizes two simple results that hold for any group: If $G_1 \leq G_2 \leq G$ with $G_2/G_1$ finite, then, for any subgroup $X$ of $G$ and any endomorphism $\phi$ of $G$, $\mid \phi(G_2)/\phi(G_1) \mid$ divides $\mid G_2/G_1 \mid$, and $\mid (G_2 \cap X)/(G_1 \cap X)\mid$ divides $\mid G_2/G_1 \mid$.
	
Now, consider the chain obtained by starting with $\phi(K)$ and intersecting successively with $\phi(H), H, K$:
	$$\phi(K) \geq \phi(K) \cap \phi(H) \geq \phi(K) \cap \phi(H) \cap H \geq \phi(K) \cap \phi(H) \cap H \cap K \quad (1).$$
The first quotient $\phi(K)/(\phi(K) \cap \phi(H))$ of (1) has order which divides $\mid K/(H \cap K)\mid$, since it is an epic image of $\phi(K)/(\phi(K \cap H)$, and the latter has order dividing $K/(H \cap K)$. The second quotient $(\phi(K) \cap \phi(H))/ (\phi(K) \cap \phi(H) \cap H)$ has order dividing $\mid \phi(H)/(H \cap \phi(H))\mid$; here we are using the second result above with $X = \phi(K)$. In a similar fashion, taking $X = \phi(H) \cap \phi(K)$, we have that the third quotient $$(\phi(K) \cap \phi(H) \cap H)/\phi(H) \cap \phi(K) \cap H \cap K$$ has order dividing $\mid H/(K \cap h)\mid.$ It, therefore, follows that the cardinality of the intersection $\mid \phi(K)/(\phi(H) \cap H \cap \phi(K) \cap K) \mid $ divides the product $$\mid H/(\phi(H) \cap H)\mid \cdot \mid K/(K \cap H)\mid \cdot \mid \phi(H)/(H \cap \phi(H))\mid,$$ and thus the claim is established after all.
\end{proof}

At this point it would seem natural to produce some examples of uniformly fully invariant subgroups of some groups. However, the reason that we do not produce many types of such subgroups is that there is only one type, because {\it every uniformly fully inert subgroup of an arbitrary group $G$ is commensurable with a fully invariant subgroup of $G$}. This result, originally proved in \cite{CD} as well as announced and reproduced in \cite{S}, is not easy to establish and proofs to date have only depended on a result established in the context of non-commutative groups. We can, however, give an elementary proof if we assume the following main:

\medskip

\noindent{\bf FACT:} {\it Every uniformly characteristically inert subgroup of a (possibly commutative) group is commensurable with a characteristic subgroup}.

\medskip

We need the following basic facts, the first of which we have already observed in Proposition \ref{prop.1} of Section \ref{IS} :

\medskip

(1) For any group $G$, every characteristic subgroup of $G \oplus G$ is fully invariant;

(2) If $H$ is a uniformly fully invariant subgroup of a group $G$, then $H \oplus H$ is uniformly fully inert in $G \oplus G$;

(3) If $A, B$ are subgroups of a group $G$ such that $A \oplus A$ is commensurable with $B \oplus B$, then $A$ is commensurable with $B$.

\medskip

In fact, in order to give some more details in proofs of (2) and (3), we just observe that the standard component-wise arguments work together with the properties of commensurability given in Section 3 successfully.

\medskip

We now have all the instruments necessary to prove the following.

\begin{theorem}\label{ufincfi}
A uniformly fully inert subgroup $H$ of a group $G$ is commensurable with a fully invariant subgroup of $G$.
\end{theorem}

\begin{proof} From fact (2), we know that $H \oplus H$ is uniformly inert in $G \oplus G$, so that $H \oplus H$ is certainly uniformly characteristically inert in $G \oplus G$. Now, applying the main FACT stated above, we know that $H \oplus H$ is commensurable with a characteristic subgroup $K$ of $G \oplus G$; from fact (1), it follows that $K$ is actually fully invariant in $G \oplus G$, and moreover it follows from Proposition \ref{dirsum} that $K = (K \cap G) \oplus (K \cap G)$ with $K \cap G$ fully invariant in $G$. So, $H \oplus H$ is commensurable with $(K \cap G) \oplus (K \cap G)$, and then it follows from fact (3) that $H$ is commensurable with the fully invariant subgroup $K \cap G$ of $G$, as wanted.
\end{proof}

Note besides that Theorem \ref{ufincfi} above provides an easy way of obtaining groups with fully inert subgroups that are {\it not} uniformly fully inert: To see that, take $G$ to be a torsion-free group of rank one such that $G = pG$ for some prime $p$. Thus, it follows from Example~\ref{rankonenmim} quoted below that $G$ has a fully inert subgroup $H$ which is not commensurable with a fully invariant subgroup of $G$, and so $H$ cannot be uniformly fully invariant, as desired.

\section{Concluding Remarks}\label{conc}

As remarked in the Introduction, this paper was not intended to be a comprehensive survey of inertia, even in the special case of Abelian groups. Nonetheless, it seems appropriate to finish off with some remarks on topics related to inertia but not specifically treated in the text.

We have given, in Section \ref{minfcert}, a fairly comprehensive treatment of inertia in free Abelian groups and also in direct sums of cyclic $p$-groups. However, two other major classes of Abelian $p$-groups have not been discussed in any detail: the classes of torsion-complete $p$-groups and totally projective $p$-groups. Both classes have been shown to have minimal full inertia in works by Goldsmith and Salce \cite{GS1} and Keef \cite{Ke} respectively. We have also not given any in-depth discussion of the situation in relation to completely decomposable groups in general -- see the works of Chekhlov \cite{Ch, C}.

Another area not discussed is the notion of {\it totally inert subgroups}: a subgroup $H$ of a group $G$ is said to be totally inert if, for every endomorphism $\phi$ of $G$, $H$ is commensurable with $\phi(H)$, or equivalently, $H \cap \phi(H)$ has finite index in both $H$ and $\phi(H)$ -- see \cite{GS3}.

A further approach to inertia, drawing on the work of the first two authors relating to fully invariant and characteristic subgroups, has been to consider the socles of fully inert and characteristically inert subgroups -- see \cite{CDGM, CDG} for further details.

Finally we mention again the work on inertial properties of not necessarily Abelian groups -- see \cite{DDR} and the comprehensive references therein.

\bigskip

\noindent{\bf Declarations:} The authors declare that no conflicts of interest arise, nor were either data or AI used while preparing and writing the current manuscript.

\end{document}